\documentclass[11pt]{elsarticle}

\usepackage[margin=1in]{geometry}

\usepackage{amsmath,amssymb,amsfonts}
\usepackage{amsthm}
\usepackage{bm}
\usepackage{cases}
\usepackage{bigints}
\usepackage{empheq}

\usepackage{graphicx}
\usepackage{graphics}
\usepackage{multirow}
\usepackage{enumitem}

\usepackage{subcaption}

\usepackage{caption}

\usepackage{booktabs} 

\usepackage[svgnames]{xcolor}
\usepackage{tcolorbox}

\definecolor{ProofBlue}{RGB}{0,0,255}

\usepackage[section]{algorithm}
\usepackage{algorithmicx}
\usepackage{algpseudocode}

\makeatletter
\newcommand{\algmargin}{\the\ALG@thistlm}
\makeatother
\newlength{\whilewidth}
\algdef{SE}[parWHILE]{parWhile}{EndparWhile}[1]
{\parbox[t]{\dimexpr\linewidth-\algmargin}{\hangindent\whilewidth\strut\algorithmicwhile\ #1\ \algorithmicdo\strut}}
{\algorithmicend\ \algorithmicwhile}\algnewcommand{\parState}[1]{\State\parbox[t]{\dimexpr\linewidth-\algmargin}{\strut #1\strut}}

\usepackage{natbib}

\usepackage{hyperref}
\hypersetup{
  colorlinks=true,
  linkcolor=ProofBlue,
  citecolor=ProofBlue,
  urlcolor=ProofBlue,
  filecolor=ProofBlue
}

\newtheorem{theorem}{Theorem}[section]

\newtheorem{lemmaa}[theorem]{\textbf{Lemma}}

\newtheorem{remark}{Remark}
\newtheorem{rem}[remark]{Remark}

\newcommand{\ag}{\mathrm{ag}}

\newcommand{\average}[1]{\ensuremath{\{\!\{#1\}\!\}}}
\newcommand{\jump}[1]{\ensuremath{[\![#1]\!]}}

\def\faceH1{\mathcal{E}_{\text{H1}}}

\newcommand{\lowH}{\mkern-1mu
  \raisebox{-0.1ex}[0pt][0pt]{\scalebox{0.9}[1]{$\scriptscriptstyle H$}}}

\def\DoF{\mathsf{D}}
\def\Kout{K_A^{\mathrm{out}}}
\def\Kin{K_A^{\mathrm{in}}}
\def\ntilde{\widetilde{\boldsymbol n}}
\def\omegaA{\omega_A}
\def\omegaAPU{\omega_A^{\mathrm{ov}}}

\begin{document}

\begin{frontmatter}

  \title{The Aggregated Grid Finite Element Method for the Poisson Equation}

\cortext[mycorrespondingauthor]{Corresponding author}
\author[lsec]{Wei Leng\corref{mycorrespondingauthor}}
\ead{wleng@lsec.cc.ac.cn}
\address[lsec]{Laboratory of Scientific and Engineering Computing, Chinese Academy of Sciences, Beijing 100190, China}

\begin{abstract}
A coarse space constructed from an existing fine grid can reduce the number of unknowns while preserving the geometry represented by the fine grid. We develop an aggregated finite element method for the Poisson problem by grouping fine elements into triangle-like aggregates over the entire domain. Each aggregate contains three coarse vertices and three polyline edges that follow the fine grid edges. Shared vertex and edge degrees of freedom further reduce global unknowns in the generally nonconforming space. Under some geometric admissibility conditions, we prove the uniform unisolvence of the aggregate degrees of freedom and derive the corresponding a priori error estimates for the resulting discretization. Furthermore, the aggregated finite element space is used to construct a two level preconditioner for the standard conforming finite element system on the fine grid.  It is proved that the spectral condition number of the preconditioned system is bounded independently of the fine grid size, the aggregate size, and their ratio. The numerical experiments confirm the predicted convergence rates and show that the number of preconditioned iterations is nearly unchanged under grid refinement.
\end{abstract}

\end{frontmatter}

\section{Introduction}

For elliptic problems, a coarse approximation space can be constructed from an existing fine grid, reducing the number of unknowns while preserving geometric details that might be lost in a direct coarse grid discretization. An early approach to the construction of such coarse approximation spaces is provided by composite finite element methods \cite{HackbuschSauter1997Composite}, which have since been extended to discontinuous Galerkin discretizations on complex domains \cite{AntoniettiGianiHouston2013Composite}. Agglomeration based discontinuous Galerkin methods provide a related construction by grouping fine elements into general polygonal and polyhedral elements and defining polynomial spaces on these aggregates \cite{Bassi2012Agglomeration}.

In unfitted finite element methods, the aggregation technique is also applied to address the problem of small intersections between grid cells and the physical domain, which can lead to ill conditioned systems and compromised stability. One approach to address these difficulties is to employ the ghost penalty stabilization technique \cite{Burman2010Ghost,Burman2015CutFEM}. Aggregation is also used to address the small cut cell problem by constraining the degrees of freedom based on neighboring interior cells \cite{Badia2018Aggregated}. The connection between these two strategies is discussed in \cite{Badia2022Linking}.

In multilevel methods for elliptic problems, local corrections efficiently reduce oscillatory error components, while coarse space corrections address the remaining smooth components \cite{xu2017algebraic}. Algebraic multigrid methods, such as the smoothed aggregation method \cite{VanekMandelBrezina1996}, construct coarse spaces from the discrete system itself. Geometric aggregation is employed for constructing coarse spaces for preconditioners in discontinuous Galerkin methods on polytopic grids \cite{Antonietti2020AgglomerationSchwarz}. The applications of aggregation in discretization and solution methods suggest a common goal: to construct an economical coarse scale representation that retains the geometry of the fine grid while effectively capturing the solution's behavior at a coarser scale.

In this work, we propose an aggregated finite element method for the scalar Poisson problem
\begin{equation}
  \label{eq:poisson}
  \begin{aligned}
    -\nabla\cdot(\kappa\nabla u) &= f
      && \text{in } \Omega,\\
    u &= g_D
      && \text{on } \partial\Omega,
  \end{aligned}
\end{equation}
with a uniformly positive diffusion coefficient $\kappa$.

An aggregated grid is constructed by grouping triangles of the fine grid into coarse elements while preserving the geometry of the fine grid.  Each coarse aggregate consists of three coarse vertices connected by three polylines composed of fine grid edges, and these polylines are referred to as virtual edges.  On this grid, we define a nonconforming finite element space in which degrees of freedom are shared at these coarse vertices and along the virtual edges, thereby further reducing the number of global unknowns.  Under geometric admissibility conditions, we establish trace estimates and uniform unisolvence of the aggregate degrees of freedom, and derive stability and a priori error estimates for the discretization.

The aggregated space is used as the auxiliary coarse space in a two level preconditioner for the conforming fine grid system.  The analysis combines a stable coarse to fine transfer, an aggregate projection, and a stable decomposition to establish a spectral condition number bound independent of the fine grid size, the aggregate size, and their ratio.

The rest of the paper is organized as follows. In Section~2, we construct the aggregated grid and the corresponding finite element method, and derive the related stability and convergence results. The two level preconditioner is developed and analyzed in Section~3. In Section~4, we present some numerical experiments. The auxiliary estimates for virtual edges are presented in Appendix~A.

\section{Grid and discretization}

In this section, we first construct the aggregated grid and state the admissibility assumptions on the aggregate elements and their virtual chains of fine edges.  The finite element space and its degrees of freedom are then defined on the aggregate elements. Finally, we introduce the interior penalty bilinear form and present the resulting stability and convergence results.

\subsection{Aggregated grid}

\subsubsection{Grid generation}
\label{sssec:agg-elem-construction}

We start with a fine triangulation $\mathcal T_h$. To construct the aggregate grid, we introduce a coarse triangulation $\mathcal T_{\lowH}$, whose vertices are also vertices of $\mathcal T_h$. The coarse grid serves as the underlying triangular geometry, and the aggregate elements are formed by grouping the fine triangles.

\begin{figure}[ht]
  \centering
  \begin{subfigure}[t]{0.28\textwidth}
    \centering
    \includegraphics[width=\linewidth]{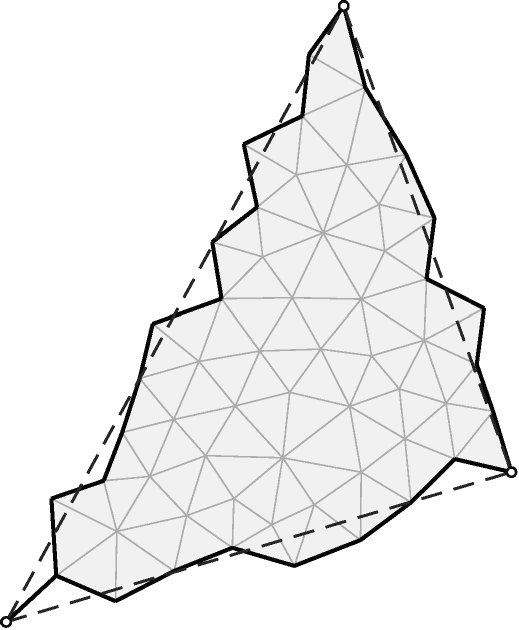}
\caption{Interior aggregate element}
  \end{subfigure}
  \hfill
  \begin{subfigure}[t]{0.30\textwidth}
    \centering
    \includegraphics[width=\linewidth]{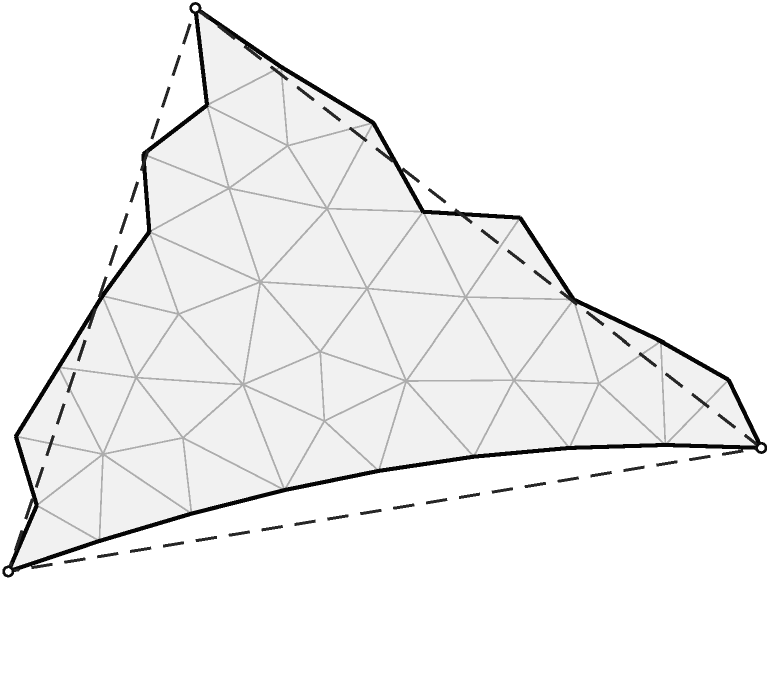}
\caption{Boundary aggregate element}
  \end{subfigure}
  \hfill
  \begin{subfigure}[t]{0.32\textwidth}
    \centering
    \includegraphics[width=\linewidth]{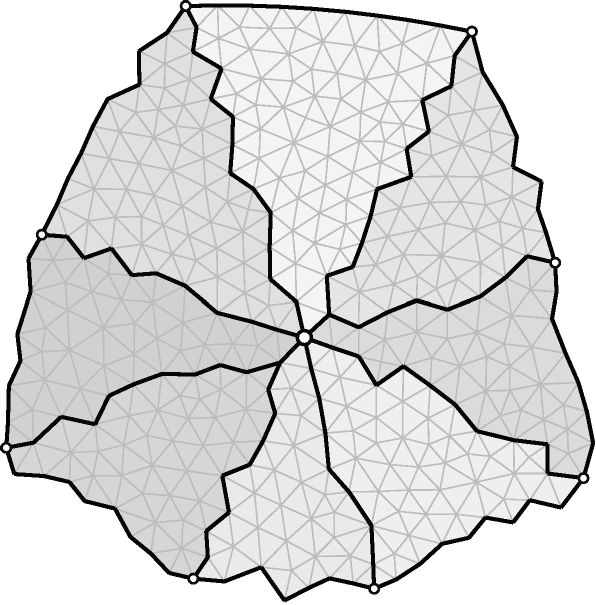}
\caption{Aggregate elements around a node}
  \end{subfigure}
\caption{Examples of aggregate elements. Each aggregate is a connected union of fine triangles. The three macrovertices are inherited from the associated coarse triangle. Virtual edges are shown by thick solid lines and the corresponding straight edges by dashed lines. A virtual edge need not consist entirely of boundary edges of the fine triangles forming the aggregate; an example is shown near the lower left vertex in (a).}
  \label{fig:agg}
\end{figure}

Each fine triangle $T\in\mathcal T_h$ is assigned to a unique coarse triangle $K\in\mathcal T_{\lowH}$. For each coarse triangle $K\in\mathcal T_{\lowH}$, let us collect the fine triangles assigned to it into
\[
  \mathcal T_h(K)
:=
\{  T\in\mathcal T_h:  T\text{ is assigned to }K \}.
\]
The union of these fine triangles forms the aggregate element
\[
A_K
:=
\bigcup_{T\in\mathcal T_h(K)} \overline{T}.
\]
When the associated coarse triangle is clear, we simply write $A$ instead of $A_K$. It is required that each $A_K$ is nonempty and connected. The aggregate mesh is
\[
\mathcal A_{\lowH}^{\mathrm{ag}}
:=
\{A_K: K\in\mathcal T_{\lowH}\}.
\]
Examples of aggregate elements are shown in Fig.~\ref{fig:agg}.

Throughout, the subscripts $h$ and $H$, as in $\mathcal T_h$ and $\mathcal T_{\lowH}$, distinguish the fine and coarse level quantities, respectively. The basic notation used in this work is summarized in Table~\ref{tab:notation}.

\begin{table}[htbp]
  \centering
  \small
  \renewcommand{\arraystretch}{1.2}
  \begin{tabular}{ccc}
    \hline
    \textbf{Object} & \textbf{Grid symbol} & \textbf{Element symbol} \\
    \hline
    Fine triangulation
      & $\mathcal T_h$
      & $T$ \\
    \hline
    Coarse triangulation
      & $\mathcal T_{\lowH}$
      & $K$ \\
    \hline
    Aggregate grid
      & $\mathcal A_{\lowH}^{\mathrm{ag}}$
      & $A_K$ or $A$ \\
    \hline
  \end{tabular}
\caption{Basic grid and element notation.}
  \label{tab:notation}
\end{table}

The aggregate $A_K$ is generally a jagged polygon with boundary vertices coming from fine grid vertices. The three \emph{macro vertices} of $A_K$ are the vertices of the coarse triangle $K$, which are also assumed to be vertices of $\mathcal T_h$. The vertices and edges of $K$ form the sets $\mathcal V(K)$ and $\mathcal E(K)$, respectively.

We orient each coarse edge $e$ from its one end $\boldsymbol a_e$ to the other end $\boldsymbol b_e$, and write
\[
  e=[\boldsymbol a_e,\boldsymbol b_e].
\]
On the aggregate grid, this edge corresponds to an oriented \emph{virtual fine edge chain}, or simply a \emph{virtual edge},
\begin{equation}
  \widetilde e
  =(\sigma_{e,1},\ldots,\sigma_{e,N_e}),
  \notag
\end{equation}
where each $\sigma_{e,j}$ is a fine grid edge, consecutive edges share an endpoint, and no fine grid edge appears more than once. The traversal of the chain begins at $\boldsymbol a_e$ and ends at $\boldsymbol b_e$. Therefore, $\widetilde e$ is a polygonal representation of $e$ on the fine grid. When no ambiguity arises, we also use $e$ in subscripts to label quantities associated with the corresponding virtual edge $\widetilde e$, such as its constituent segments $\sigma_{e,j}$.

We denote the set of virtual edges associated with $A_K$ by
\[
  \mathcal E(A_K)
  :=
  \{\widetilde e:e\in\mathcal E(K)\}.
\]
Note that if a straight edge $e$ is shared by two coarse triangles $K_1$ and $K_2$, then the corresponding virtual edge $\widetilde e$ is also shared by the two associated aggregates $A_{K_1}$ and $A_{K_2}$. A virtual edge of $A_K$ need not be contained in $\partial A_K$, it may include fine grid edges that are not edges of any fine triangle in $A_K$, as illustrated in Fig.~\ref{fig:agg} (a) and (c).  We denote by $\mathcal{E}_{\lowH}^{\mathrm{ag},\circ}$ and $\mathcal{E}_{\lowH}^{\mathrm{ag},\partial}$ the sets of interior and boundary virtual edges, respectively, and set
\[
  \mathcal{E}_{\lowH}^{\mathrm{ag}}
  :=
  \mathcal{E}_{\lowH}^{\mathrm{ag},\circ}
  \cup
  \mathcal{E}_{\lowH}^{\mathrm{ag},\partial}.
\]

Next we define the outward normal of a virtual edge. Let us fix $K\in\mathcal T_{\lowH}$ and orient $\partial K$ counterclockwise. For each $e\in\mathcal E(K)$, label its endpoints $\boldsymbol a_e$ and $\boldsymbol b_e$ according to the induced order, and orient both $e$ and its associated virtual edge $\widetilde e$ from $\boldsymbol a_e$ to $\boldsymbol b_e$. Thus, the outward unit normal $\boldsymbol n_e$ to $K$ along $e$ points to the right of the traversal direction. The outward unit normal $\widetilde{\boldsymbol n}_e$ on $\widetilde e$ is defined through the same convention applied segment by segment. For each segment $\sigma_{e,j}$ of $\widetilde e$, we choose a perpendicular unit vector that points in the direction to the right of the segment's traversal direction, and define the collection of them on all segments of $\widetilde e$ as the outward normal on $\widetilde e$. We note that the term outward on $\widetilde e$ refers to the above orientation convention, not necessarily the geometric outward direction from $A_K$, since $\widetilde e$ may extend away from $\partial A_K$.

The aggregate generation procedure is presented in Algorithm~\ref{alg:agg-grid-generation}, which should be regarded as a grid generation heuristic for constructing candidate aggregate elements and their associated virtual edge.  The procedure alone does not guarantee the geometric assumption required for stability and convergence.

\begin{algorithm}[htbp]
\caption{Generation of aggregate elements and virtual edges}
\label{alg:agg-grid-generation}
\begin{algorithmic}[1]
\Require coarse grid $\mathcal T_{\lowH}$, fine grid $\mathcal T_h$, with every
coarse grid vertex also a vertex of $\mathcal T_h$
\Ensure aggregate grid $\mathcal A_{\lowH}^{\mathrm{ag}}$
\ForAll{$T\in\mathcal T_h$}
  \State compute the centroid $x_T$ and assign
  $T$ to $K$ if $x_T\in K$
\EndFor
\State improve the aggregate connectivity by local reassignment near
coarse vertices
\State locally reassign a fine triangle to an aggregate,  if two of the triangle's neighboring triangles belong to that aggregate and the centroid of the triangle lies slightly outside the corresponding coarse triangle.
\ForAll{$K\in\mathcal T_{\lowH}$}
  \State set $A_K=\bigcup_{T\in\mathcal T_h(K)}T$
\EndFor
\State Mark all fine edges on $\partial A_K$ for every aggregate
  $A_K\in\mathcal A_{\lowH}^{\ag} $
\ForAll{coarse edges $e=[\boldsymbol a_e,\boldsymbol b_e]$}
  \State choose an oriented fine edge chain from
  $\boldsymbol a_e$ to $\boldsymbol b_e$ using the marked fine edges
\EndFor
\end{algorithmic}
\end{algorithm}

The repair and adjustment operations in steps 4 and 5 of Algorithm~\ref{alg:agg-grid-generation} provide local safeguards.  They remove some potential disconnected pieces produced by a pure centroid assignment. Their thresholds are chosen in the implementation and do not enter the definition of the finite element. In Section 4, we present some examples of the aggregate grids used in the numerical experiments.

\subsubsection{Geometric assumptions and admissibility}
\label{sssec:agg-geometry}
The definitions of the admissibility conditions involve some geometric notions related to virtual edges, namely, the deviation, the projected coordinates, and the scan multiplicity, which are defined as follows.

We assume that the fine and coarse triangulations $\mathcal T_h$ and $\mathcal T_{\lowH}$ are shape regular and quasi-uniform, with grid sizes
\[
  h:=\max_{T\in\mathcal T_h}\operatorname{diam}(T),
  \qquad
  H:=\max_{K\in\mathcal T_{\lowH}}\operatorname{diam}(K).
\]
For the aggregate $A=A_K$ corresponding to $K$, we use $H_A:=\operatorname{diam}(A)$ to denote its diameter.

The virtual edge \(\widetilde e\) is allowed to oscillate about its corresponding straight edge \(e\). We measure the absolute geometric deviation of the virtual edge \(\widetilde e\) from its associated straight edge \(e\) by the maximum pointwise deviation
\begin{equation}
\label{eq:agg-pk-strip-condition}
\rho_{\widetilde e}
:=
\max_{\boldsymbol{x}\in\widetilde e}
\operatorname{dist}
\bigl(\boldsymbol{x},e\bigr).
\end{equation}
Thus, the virtual edge \(\widetilde e\) lies within a strip of width \(2\rho_{\widetilde e}\) around its associated straight edge \(e\). Let $H_e(K)$ denote the altitude of a coarse triangle $K$ relative to its edge $e$. We define the \textit{relative deviation} as
\[
  \delta_e := \frac{\rho_{\widetilde e}}{\min_{K:\,e\in\mathcal E(K)} H_e(K)},
\]
and the corresponding grid-wide deviation parameter is
\begin{equation}
  \label{eq:relative_deviation}
  \delta_{\lowH}
  :=
  \max_{\widetilde e \in\mathcal E_{\lowH}^{\mathrm{ag}}} \delta_e.
\end{equation}
For each coarse triangle $K$ and each $e\in \mathcal E(K)$, we have $\rho_{\widetilde e}\le\delta_e H_e(K)\le\delta_{\lowH}H$.

\begin{figure}[htbp]
  \centering
  \begin{subfigure}[t]{0.40\textwidth}
    \centering
    \includegraphics[width=\linewidth]{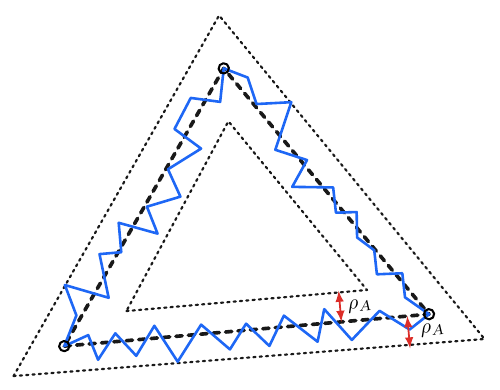}
\caption{Inner and outer triangular envelopes with offset $\rho_A$.}
  \end{subfigure}
  \hspace{1cm}
  \begin{subfigure}[t]{0.40\textwidth}
    \centering
    \includegraphics[width=\linewidth]{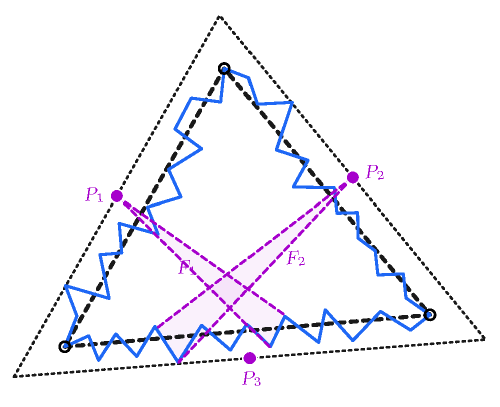}
\caption{Two scan fans used in the trace argument.}
  \end{subfigure}
\caption{ Geometry configuration for the aggregate admissibility conditions. Black dotted lines indicate the inner and outer triangular envelopes $\Kin$ and $\widehat K_A^{\mathrm{out}}$, black dashed lines indicate the edges of the associated coarse triangle $K$, and blue lines indicate the virtual edges of $A_K$. Panel~(a) illustrates the offset distance $\rho_A$. In panel~(b), the two scan fans used in the trace argument are shown in purple, with purple points marking the midpoints of the outer triangle's edges. \label{fig:aggregate-geometry-fans} }
\end{figure}

For each aggregate element $A=A_K$, set
\[
  \rho_A
  :=
  \max_{\widetilde e\in\mathcal E(A)}
  \rho_{\widetilde e}.
\]
Offsetting the sides of $K$ inward and outward by $\rho_A$ gives the
triangular envelopes $\Kin$ and $\widehat K_A^{\mathrm{out}}$,
respectively, both are homothetic to $K$ about its incenter and satisfy
\[
  \Kin
  \subseteq A
  \subseteq \widehat K_A^{\mathrm{out}}.
\]
Furthermore, we define the outer envelope of $A$ within the physical domain by
\[
  \Kout
  :=
  \widehat K_A^{\mathrm{out}} \cap\overline\Omega.
\]
Consequently,
\[
  \Kin
  \subseteq A
  \subseteq \Kout
  \subseteq \overline\Omega.
\]
See Fig.~\ref{fig:aggregate-geometry-fans} (a) for illustration.

For each straight edge $e=[\boldsymbol a_e,\boldsymbol b_e]\in\mathcal E(K)$, let
\[
  |e| :=|\boldsymbol b_e-\boldsymbol a_e|,
  \qquad
  \boldsymbol t_e
  :=\frac{\boldsymbol b_e-\boldsymbol a_e}{|e|}.
\]
We define the projected coordinate by
\[
  s_e(\boldsymbol x)
  :=(\boldsymbol x-\boldsymbol a_e)\cdot\boldsymbol t_e,
  \qquad \boldsymbol x\in\mathbb R^2.
\]
Thus, $s_e(\boldsymbol a_e)=0$ and $s_e(\boldsymbol b_e) = |e|$. The orthogonal projection onto the supporting line $\mathrm{aff}(e)$ is defined by
\begin{equation*}
  \pi_e(\boldsymbol x) := \boldsymbol a_e + s_e(\boldsymbol x).
\end{equation*}
The normalized projected coordinate is defined by
\begin{equation*}
  \widehat{s}_e(\boldsymbol x) := \frac{s_e(\boldsymbol x)}{|e|}.
\end{equation*}
Let $\widetilde e$ be the associated virtual edge oriented from $\boldsymbol a_e$ to $\boldsymbol b_e$, and let $\boldsymbol t_{\widetilde{e},j}$ denote the corresponding unit tangent on each segment $\sigma_{e,j}$.  The weighted projected edge moments below use the signed integral
\[
  \int_{\widetilde e} f\,d s_e
  :=
  \sum_{j=1}^{N_e}
  \int_{\sigma_{e,j}} f\, (\boldsymbol t_e\cdot\boldsymbol t_{\widetilde e,j}) \, d\ell,
  \qquad f\in L^1(\widetilde e),
\]
where $d\ell$ denotes arc length on each segment. Equivalently, $d s_e=\boldsymbol t_e\cdot d\boldsymbol x$.  Since the virtual edge joins $\boldsymbol a_e$ to $\boldsymbol b_e$,
\[
  \int_{\widetilde e}d s_e
  =\boldsymbol t_e\cdot
    (\boldsymbol b_e-\boldsymbol a_e)
  = |e|.
\]

We next introduce the fan scan multiplicity used in the trace theorem. Let $\widetilde e$ be a virtual edge of $A_K$ corresponding to a reference edge $e$ of $K$. Take the midpoints of the two edges of $\Kout$ not parallel to $e$ as \emph{observation points}, as shown in Fig.~\ref{fig:aggregate-geometry-fans} (b). For either observation point $\boldsymbol p$ and each $j=1,\ldots,N_e$, define the \emph{fan triangle}
\begin{equation}
  \label{eq:fan}
  F_{e,j}(\boldsymbol p)
  :=
  \left\{
    (1-\lambda)\boldsymbol p+\lambda\boldsymbol y:
    0\leq\lambda\leq1,\quad
    \boldsymbol y\in\sigma_{e,j}
  \right\}.
\end{equation}
The \emph{fan} generated from $\boldsymbol p$ is the collection of triangles
\[
  \mathcal F_e(\boldsymbol p)
  :=
  \{F_{e,j}(\boldsymbol p):j=1,\ldots,N_e\}.
\]
The pointwise scan multiplicity of the fan $\mathcal F_e(\boldsymbol p)$ is defined by
\begin{equation}
  \label{eq:scan_multiplicity}
  \mathfrak m_{e,\boldsymbol p}(\boldsymbol x)
  :=
  \sum_{j=1}^{N_e}
  \left.
  \chi_{F_{e,j}(\boldsymbol p)^\circ}
  \right|_{\boldsymbol x},
  \qquad \boldsymbol x\in\mathbb R^2.
\end{equation}
where $(\cdot)^\circ$ denotes the interior. Thus, $\mathfrak m_{e,\boldsymbol p}(\boldsymbol x)$ counts the fan triangles whose interiors contain $\boldsymbol x$. For the two observation points $\boldsymbol p$ and $\boldsymbol p'$ associated with $\widetilde e$, define the \emph{fan scan multiplicity} of $\widetilde e$ by
\begin{equation}
  \label{eq:scan_multiplicity2}
  \mathfrak m_e
  :=
  \max_{\boldsymbol q\in\{\boldsymbol p,\boldsymbol p'\}}
  \max_{\boldsymbol x\in\mathbb R^2}
  \mathfrak m_{e,\boldsymbol q}(\boldsymbol x).
\end{equation}

For a virtual edge $\widetilde e$ of an aggregate $A$, the subsequent analysis does not require the fan triangles defined in \eqref{eq:fan} to lie within $A$. We require, however, that they remain in the closure of the physical domain:
\begin{equation}
  \label{eq:fan_bdry}
  F_{e,j}(\boldsymbol p)\subset\overline{\Omega},
  \qquad j=1,\ldots,N_e,
\end{equation}
for each of the two observation points $\boldsymbol p$ associated with $\widetilde e$. Boundary virtual edges follow the physical boundary and, when this boundary is sufficiently regular, are usually less jagged than interior virtual edges, whose geometry results from grouping fine triangles mainly according to centroids, see Fig.~\ref{fig:agg} (b) for example.

\paragraph{Assumption (admissible aggregate family)}
We restrict our analysis to aggregate grids that satisfy the following admissibility assumptions, with fixed positive constants $M_{\mathrm{scan}}$ and $M_{\mathrm{proj}}$,  independent of the grid sizes $h$ and $H$ and the individual aggregates.

\begin{enumerate}[label=\textnormal{(G\arabic*)},leftmargin=2.4em]
\item \emph{Shape regularity:} The fine and coarse triangulations \(\mathcal{T}_h\) and \(\mathcal{T}_{\lowH}\) are uniformly shape regular and quasi-uniform, and the vertices of \(\mathcal{T}_{\lowH}\) are also vertices of \(\mathcal{T}_{h}\).

\item \emph{Aggregate topology:} Each aggregate element \(A_K\) is a simply connected polygonal region.

\item \emph{Edge fan scan multiplicity:} For every aggregate $A$ and every virtual edge $\widetilde e$ of $A$, the corresponding fans satisfy the domain containment condition \eqref{eq:fan_bdry}, and their scan multiplicity is uniformly bounded by
\[
   \mathfrak m_e \le M_{\mathrm{scan}}.
\]

\item \emph{Projected coordinate variation:} For every aggregate $A$ and every virtual edge $\widetilde e$ associated with $A$, the total variation of the projected coordinate is uniformly bounded by
\begin{equation}
    \label{eq:total_project_length}
    \frac1{|e|} \int_{\widetilde e} |\mathrm d s_e|
    \le M_{\mathrm{proj}}.
\end{equation}
\end{enumerate}

\begin{figure}[htbp]
  \centering
  \begin{subfigure}[t]{0.30\textwidth}
    \centering
    \includegraphics[width=\linewidth]{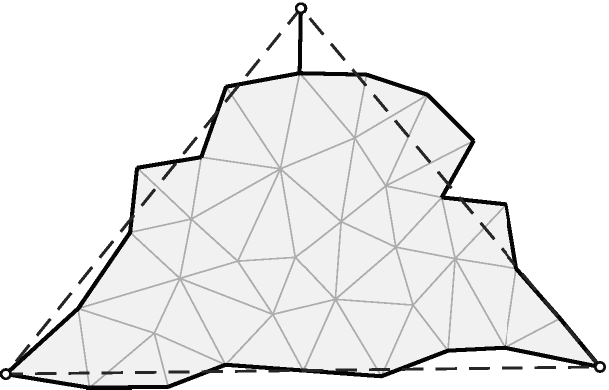}
  \end{subfigure}
  \begin{subfigure}[t]{0.30\textwidth}
    \centering
    \includegraphics[width=\linewidth]{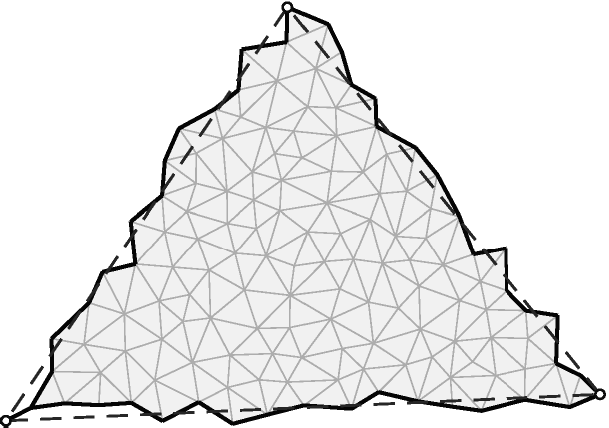}
  \end{subfigure}
  \begin{subfigure}[t]{0.30\textwidth}
    \centering
    \includegraphics[width=\linewidth]{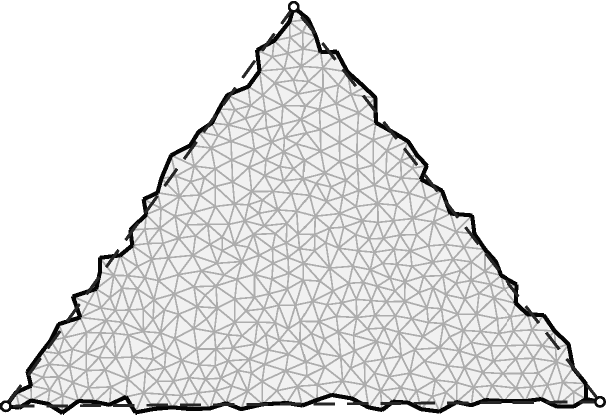}
  \end{subfigure}
\caption{Illustration of the deviation under successive grid refinement, with fine grid sizes $h$, $h/2$, and $h/4$.}
  \label{fig:deviation}
\end{figure}

\begin{rem}We impose a separate bound on the relative geometric deviation
$\delta_{\lowH}$, namely
\begin{equation}
    \label{eq:deltaH}
    \delta_{\lowH}<\delta_0,
\end{equation}
where $\delta_0>0$ is a fixed threshold to be determined in the subsequent analysis. For a fixed coarse triangulation $\mathcal T_{\lowH}$, we assume that the relative geometric deviation $\delta_{\lowH}=\delta_{\lowH}(h)$ tends to zero as the underlying fine triangulation $\mathcal T_h$ is refined:
\[
    \delta_{\lowH}(h)\longrightarrow0
    \qquad\text{as }h\longrightarrow0.
\]
This assumption ensures that the small deviation condition \eqref{eq:deltaH} can be satisfied by sufficient refinement of the fine grid.  We expect a linear decay $\delta_{\lowH}(h)=\mathcal O(h)$ for fixed $H$, but neither this rate nor its establishment is required here. Figure~\ref{fig:deviation} illustrates the behavior of the deviation under successive grid refinement.

\end{rem}

\subsubsection{Trace estimates on aggregated elements}

We use the following outward extension form of the domain inverse estimate for polynomials. It follows from the arguments in \cite[Lemmas~2.4--2.5]{chen2021adaptive}, applied to $\mathbb P_k$ rather than $\mathbb Q_k$.

\begin{lemmaa}\label{lem:polynomial-extension}
Let $K\subset\mathbb R^2$ be a nondegenerate triangle with incenter $\boldsymbol c_K$ and inradius $r_K$. For $\rho\ge0$, let $K^{\mathrm{out}}_{\rho}$ be the triangle obtained by shifting each supporting line of $K$ outward by the normal distance $\rho$. Equivalently,
\[
  K^{\mathrm{out}}_{\rho}
  =
  \boldsymbol c_K
  +
  \left(1+\frac{\rho}{r_K}\right)
  (K-\boldsymbol c_K).
\]
Then, for every integer $k\ge0$ and every $p_k\in\mathbb P_k(K)$,
\begin{equation}
\label{eq:polynomial-extension-explicit}
  \|p_k\|_{L^2(K^{\mathrm{out}}_\rho)}
  \le
  \left[
    \mathsf T\!\left(1+\frac{2\rho}{r_K}\right)
  \right]^{k+\frac32}
  \|p_k\|_{L^2(K)},
  \qquad
  \mathsf T(t):=t+\sqrt{t^2-1},\quad t\ge1,
\end{equation}
where the same notation $p_k$ denotes its polynomial continuation outside $K$. In particular, if $\rho/r_K\le R_0$ for a fixed constant $R_0$, then
\begin{equation}
\label{eq:polynomial-extension}
  \|p_k\|_{L^2(K_{\rho}^{\mathrm{out}})}
  \le C\|p_k\|_{L^2(K)},
\end{equation}
where $C$ depends only on $k$ and $R_0$.
\end{lemmaa}
The power $k+\tfrac32$ appearing in \eqref{eq:polynomial-extension-explicit} differs from the power $2k+\tfrac32$ in \cite[Lemma~2.4]{chen2021adaptive} because the auxiliary polynomial arising in the one dimensional reduction has degree at most $k+1$ when working with $\mathbb P_k$, whereas the corresponding degree is $2k+1$ for $\mathbb Q_k$.

Throughout the subsequent analysis, the polynomial degree $k$ is fixed. We therefore absorb its contribution, together with the fixed geometric bounds on the enlargement ratio, into a generic constant $C$, independent of the grid sizes, as in \eqref{eq:polynomial-extension}.

Under the assumption that the relative deviation $\delta_{\lowH}$ is bounded, Lemma~\ref{lem:polynomial-extension} and the inclusion $\Kin \subset A$ yield, for every $p_k\in\mathbb P_k(A_K)$,
\begin{equation}
  \label{eq:polynomial-extension-A}
  \|p_k\|_{L^2(\Kout)}
  \le C\|p_k\|_{L^2(\Kin)}
  \le C\|p_k\|_{L^2(A)}.
\end{equation}

\begin{lemmaa}\label{lem:fan}
  Let $K$ be a shape regular triangle whose interior angles are bounded below by $\alpha_0>0$, let $e \in \mathcal E(K)$ be one of its edges. Denote by $H_e$ the altitude of $K$ relative to $e$, and let $\boldsymbol p_e^{(1)}$ and $\boldsymbol p_e^{(2)}$ denote the observation points of virtual edge $\widetilde e$ associated with $e$. Assume that $\rho_e \le r_K$, where $r_K$ is the inradius of $K$.  Let
\[
  \sigma_{e,j}
  =
  [\boldsymbol q_{e,j}^{-},\boldsymbol q_{e,j}^{+}]
\]
be a constituent fine grid edge of the virtual edge $\widetilde e$.

Suppose that the deviation of $\widetilde e$ satisfies
\begin{equation}
\label{eq:fan-delta-small}
  \delta_e
  \le
  \frac12\sin\!\left(\frac{\alpha_0}{12}\right),
\end{equation}
and that the fine grid edge $\sigma_{e,j}$ of $\widetilde e$ satisfies
\begin{equation}
\label{eq:fan-edge-short}
  \ell_{e,j}:=
  |\sigma_{e,j}|
  \le
  \left(\frac12-\delta_e\right)H_e
  \sin\!\left(\frac{\alpha_0}{24}\right).
\end{equation}
Then one can choose an observation point
\[
  \boldsymbol p_{e,j}\in\{\boldsymbol p_e^{(1)},\boldsymbol p_e^{(2)}\}
\]
such that the two base angles of the fan triangle satisfy
\begin{equation}
\label{eq:fan-base-angle}
  \angle
  \boldsymbol p_{e,j}\boldsymbol q_{e,j}^{-}\boldsymbol q_{e,j}^{+}
  \ge \frac{\alpha_0}{24},
  \qquad
  \angle
  \boldsymbol p_{e,j}\boldsymbol q_{e,j}^{+}\boldsymbol q_{e,j}^{-}
  \ge \frac{\alpha_0}{24}.
\end{equation}
Moreover, the normal distance from $\boldsymbol p_{e,j}$ to  $\operatorname{aff}(\sigma_{e,j})$ is uniformly comparable to the local grid size $H_e$. More precisely, if $\boldsymbol\tau_{e,j}$ denotes the unit tangent to $\sigma_{e,j}$, then
\begin{equation}
\label{eq:fan-distance-bound}
  c_{\mathrm f}H_e
  \le
  d_{e,j} :=
  \left|
    (\boldsymbol q_{e,j}^{-}- \boldsymbol p_{e,j})
    \times \boldsymbol\tau_{e,j}
  \right|
  \le
  C_{\mathrm f}H_e,
\end{equation}
where $c_{\mathrm f}>0$ and $C_{\mathrm f}>0$ depend only on the shape regularity constants and on $\delta_e$.
\end{lemmaa}

The preceding fan lemma leads to the following trace estimates for aggregate elements.
\begin{theorem}\label{thm:agg-trace-estimate}
Let $\mathcal A_{\lowH}^{\mathrm{ag}}$ be an aggregate grid satisfying the admissibility assumptions (G1)--(G4) and the smallness conditions \eqref{eq:fan-delta-small} and \eqref{eq:fan-edge-short}. Let $A:=A_K\in\mathcal A_{\lowH}^{\mathrm{ag}}$ be any aggregate element. Then there exists a constant $C>0$, depending only on the uniform geometric constants in (G1)--(G4), such that, for every virtual edge $\widetilde e\in\mathcal E(A)$ and every $w\in H^1(\Kout)$,
\begin{equation}
    \label{eq:trace_omegaA}
    \|w\|_{L^2(\widetilde e)}^2
    \le
    C\left(
      H^{-1}\|w\|_{L^2(\Kout)}^2
      +
      H\|\nabla w\|_{L^2(\Kout)}^2
    \right).
\end{equation}
Moreover, for each fixed polynomial degree $k\ge1$, there exists a constant $C_{\mathrm{tr}}>0$, depending only on $k$ and the same geometric constants, such that, for every $\widetilde e\in\mathcal E(A)$ and every $v_k\in\mathbb P_k(A)$,
\begin{equation}
    \label{eq:agg-polynomial-trace}
    \|v_k\|_{L^2(\widetilde e)}
    \le
    C_{\mathrm{tr}}H^{-1/2}\|v_k\|_{L^2(A)}.
\end{equation}
Both constants are independent of $h$, $H$, and the particular aggregate.
\end{theorem}

\begin{proof}
We first prove the estimates for a smooth function and then use density. For each fixed fine edge $\sigma_{e,j}$ of $\widetilde e$, choose the observation point $\boldsymbol p_{e,j}$ supplied by Lemma~\ref{lem:fan}. To simplify the notation below, omit the index $j$ and denote this point by $\boldsymbol p_e$. Let
\[
    \boldsymbol\gamma_{e,j}(\ell)
    =
    \boldsymbol q_{e,j}^{-}
    +\ell\boldsymbol\tau_{e,j},
    \qquad
    0\le \ell\le \ell_{e,j},
\]
be the arclength parametrization of $\sigma_{e,j}$. Then the fan triangle $F_{e,j}(\boldsymbol p)$ in \eqref{eq:fan} is parametrized by
\begin{equation}
    \label{eq:fan_mapping}
    \Phi_{e,j}(\rho,\ell)
    :=
    \boldsymbol p_e
    +\rho\bigl(\boldsymbol\gamma_{e,j}(\ell)-\boldsymbol p_e\bigr),
    \qquad
    (\rho,\ell)\in[0,1]\times[0,\ell_{e,j}].
\end{equation}
The Jacobian of the mapping \eqref{eq:fan_mapping} is
\[
    J_{e,j}(\rho,\ell)
    =
    \left|\det D\Phi_{e,j}(\rho,\ell)\right|
    =
    \rho d_{e,j},
\]
which, together with Lemma~\ref{lem:fan}, yields
\[
    c_{\mathrm f}\rho H_e
    \le
    J_{e,j}(\rho,\ell)
    \le
    C_{\mathrm f}\rho H_e.
\]
In particular, the change of variables satisfies
\[
    d\boldsymbol x
    =
    J_{e,j}(\rho,\ell)\,d\rho\,d\ell
    \simeq
    H_e\rho\,d\rho\,d\ell.
\]

For $w\in C^1(\overline A)$, the fundamental theorem of calculus along each ray gives
\begin{align}
  |w(\boldsymbol\gamma_{e,j}(\ell))|^2
  &=\int_0^1
    \frac{d}{d\rho}
    \left(\rho^2|w(\Phi_{e,j}(\rho,\ell))|^2\right)\,d\rho \notag\\
  &\le C\int_0^1 \rho
    \left.
    \Bigl(|w|^2+H|w|\,|\nabla w|\Bigr)
    \right|_{\boldsymbol x=\Phi_{e,j}(\rho,\ell)}
    \,d\rho,
  \label{eq:w_abs}
\end{align}
where we have used
\[
    \left|
      \frac{d}{d\rho}w(\Phi_{e,j}(\rho,\ell))
    \right|
    \le
    |\boldsymbol\gamma_{e,j}(\ell)-\boldsymbol p_e|
    |\nabla w(\Phi_{e,j}(\rho,\ell))|
    \le CH|\nabla w(\Phi_{e,j}(\rho,\ell))|.
\]
Multiplying \eqref{eq:w_abs} by $d\ell$ and integrating over $\sigma_{e,j}$, the Jacobian lower bound gives
\begin{align}
    \int_{\sigma_{e,j}}|w|^2\,d\ell
    &\le C\left(
      H^{-1}\int_{F_{e,j}(\boldsymbol p)}|w|^2\,d\boldsymbol x
      +
      \int_{F_{e,j}(\boldsymbol p)}
      |w|\,|\nabla w|\,d\boldsymbol x
      \right).
      \label{eq:agg-fan-local-h1}
\end{align}

The scan multiplicity definition \eqref{eq:scan_multiplicity} and (G3) give, for every nonnegative $f$,
\[
    \sum_j\int_{F_{e,j}(\boldsymbol p)}f
    \le \mathfrak m_e\int_{\Kout} f
    \le M_{\mathrm{scan}}\int_{\Kout} f,
\]
Applying these bounds to \eqref{eq:agg-fan-local-h1}, and using Cauchy--Schwarz for the mixed term, yields
\begin{equation*}
    \begin{aligned}
      \int_{\widetilde e}|w|^2\,d\ell
      &\le C 
        \left(H^{-1}\|w\|_{L^2(\Kout)}^2
        +\|w\|_{L^2(\Kout)}\|\nabla w\|_{L^2(\Kout)}\right),
    \end{aligned}
\end{equation*}
thus we have \eqref{eq:trace_omegaA}. Combining with \eqref{eq:polynomial-extension-A} shows \eqref{eq:agg-polynomial-trace}.
\end{proof}

\subsection{Aggregated FEM space and discretization}

We now define the scalar finite element space on the aggregate grid. On each aggregate $A=A_K$, the local space is $\mathbb P_k(A)$, with $k\ge1$. For $k\ge2$, choose a fixed basis $\{q_j\}_{j=1}^{k-1}$ of $\mathbb P_{k-2}([0,1])$. Set $N_c=(k-1)(k-2)/2$. For $k\ge3$, let $\{r_j\}_{j=1}^{N_c}$ be a basis of $\mathbb P_{k-3}(K)$ obtained from a fixed reference basis by an affine change of variables. Polynomial continuation is understood whenever $q_\ell$ or $r_j$ is evaluated outside its defining domain.

For $p_k\in\mathbb P_k(A)$, define the local degrees of freedom by
\begin{align}
  \mathsf D_{\boldsymbol v}(p_k)
  &:=p_k(\boldsymbol v),
  && \boldsymbol v\in\mathcal V(K),
  \label{eq:agg-pk-vertex-dof}
  \\[0.3em]
  \mathsf D_{\widetilde e,j}(p_k)
  &:= \frac{1}{|e|} \int_{\widetilde e}
      p_k(\boldsymbol x)\,
      q_j\!\left(\widehat{s}_e(\boldsymbol x)\right)\,
      \mathrm d s_e,
  && \widetilde e\in\mathcal E(A),\quad
     j=1,\ldots,k-1,
  \label{eq:agg-pk-edge-dof}
  \\[0.3em]
  \mathsf D_{A,j}(p_k)
  &:=\frac{1}{|K|}
    \int_A p_k(\boldsymbol x) r_j (\boldsymbol x)\,
    \mathrm d\boldsymbol x,
  && j=1,\ldots,N_c.
  \label{eq:agg-pk-cell-dof}
\end{align}
There are no edge moments for $k=1$ and no cell moments for $k\le2$. Moreover, we denote by $\mathcal D_A(p_k)$ the degree of freedom vector of \eqref{eq:agg-pk-vertex-dof}-\eqref{eq:agg-pk-cell-dof}.

For sufficiently small relative deviation of the virtual edges, the next theorem shows that the aggregated degrees of freedom \eqref{eq:agg-pk-vertex-dof}--\eqref{eq:agg-pk-cell-dof} are uniformly stable and unisolvent on $\mathbb P_k(A)$.

\begin{theorem}\label{thm:agg-pk-stable-unisolvence}
Let $\mathcal A_{\lowH}^{\mathrm{ag}}$ be an aggregate grid satisfying the admissibility assumptions (G1)--(G4) and the smallness conditions \eqref{eq:fan-delta-small} and \eqref{eq:fan-edge-short}, and let $A_K\in\mathcal A_{\lowH}^{\mathrm{ag}}$ be any aggregate element. For each fixed polynomial degree $k\ge 1$, there exist constants $c_*>0$, $C_*>0$, and $\delta_{\rm dof}>0$, depending only on $k$, the fixed edge and cell test bases, and the uniform geometric constants, but not on $H$ or on the particular aggregate, such that, whenever
\begin{equation}
    \label{eq:deviation_solvability}
    \delta_{\lowH}\le \delta_{\rm dof}
\end{equation}
we have
\begin{equation}
    c_* H^{-1}\|p_k\|_{L^2(A)}
    \le \|\mathcal D_A(p_k)\|_{\ell^2}
    \le C_* H^{-1}\|p_k\|_{L^2(A)}
    \qquad \forall p_k\in \mathbb P_k(A).
    \label{eq:agg-pk-stable-unisolvence}
\end{equation}
Consequently, the degrees of freedom \eqref{eq:agg-pk-vertex-dof}--\eqref{eq:agg-pk-cell-dof} are unisolvent on $\mathbb P_k(A)$, uniformly over the admissible family of aggregate elements.
\end{theorem}

\begin{proof}
To prove unisolvence, we compare the aggregate degrees of freedom with those on the associated triangle, treating the former as perturbations of the latter.

\emph{The reference degree of freedom system.} Fix $p_k\in \mathbb P_k(A)$. Let $K$ be the straight triangle associated with the aggregate $A$.  We first introduce the standard degrees of freedom functionals on $K$:
\begin{align}
    \DoF_{\boldsymbol v}^0(p_k)
    &:=p_k(\boldsymbol v),
    && \boldsymbol v \in \mathcal V(K)         \label{eq:pk-vertex-dof}\\
    \DoF_{e,j}^0(p_k)
    &:= \frac{1}{|e|} \int_{e}
      p_k(\boldsymbol x)\,
      q_j\!\left(\widehat{s}_e(\boldsymbol x)\right)\,
      \mathrm d s,
    && e\in\mathcal E(K),\quad j=1,\ldots,k-1,              \label{eq:pk-edge-dof}\\
    \DoF_{K,j}^0(p_k)
    &:=\frac1{|K|}\int_K p_k(\boldsymbol x)r_j(\boldsymbol x)\,\mathrm d\boldsymbol x,
    && j=1,\ldots,N_c .                     \label{eq:pk-cell-dof}
\end{align}
The vector consisting of these vertex values, edge moments, and cell moments is denoted by $\mathcal D_0(p_k)$, and its $\ell^2$ norm is $\|\mathcal D_0(p_k)\|_{\ell^2}$. These functionals are the standard unisolvent $\mathbb P_k$ functionals on the straight triangle. Finite dimensional norm equivalence after affine scaling to a reference triangle, together with the uniform polynomial norm comparison between $K$ and $A$, gives constants $c_0,C_0>0$ such that
\begin{equation}
    c_0 H^{-1}\|p_k\|_{L^2(A)}
    \le \|\mathcal D_0(p_k)\|_{\ell^2}
    \le C_0 H^{-1}\|p_k\|_{L^2(A)}.
    \label{eq:agg-pk-straight-stability}
\end{equation}

\emph{Perturbation estimates.} We next estimate the differences between the aggregated functionals \eqref{eq:agg-pk-vertex-dof}-\eqref{eq:agg-pk-cell-dof}  and their counterparts \eqref{eq:pk-vertex-dof}-\eqref{eq:pk-cell-dof} on $K$. The vertex functionals coincide. For each virtual edge $\widetilde e$, the edge moment remainder is
\begin{align}
    R_{e,j}(p_k)
    &:=\DoF_{\widetilde e,j}(p_k)-\DoF_{e,j}^0(p_k)
      \notag\\
    &=\frac{1}{|e|}\int_{\widetilde e}
      \Bigl[
      p_k(\boldsymbol x)
      -p_k\bigl(
      \pi_e(\boldsymbol x)
      \bigr)
      \Bigr]\,
      q_j\!\left( \widehat{s}_e(\boldsymbol x)\right)
      \,\mathrm d s_e .
      \label{eq:agg-pk-edge-remainder}
\end{align}
For $\boldsymbol x\in\widetilde e$, set $\boldsymbol y= \pi_e(\boldsymbol x)$.  By the definition of deviation \eqref{eq:agg-pk-strip-condition}, the segment $[\boldsymbol y,\boldsymbol x]$ lies in $\Kout$, and hence by the fundamental theorem of calculus, the scaled polynomial inverse estimates on $\Kout$, followed by \eqref{eq:polynomial-extension-A} yield
\begin{align}
    \label{eq:p_minus_p}
    \Bigl|p_k(\boldsymbol x)-p_k(\boldsymbol y)\Bigr|
    &\le |\boldsymbol x-\boldsymbol y|
      \|\nabla p_k\|_{L^\infty(\Kout)} \nonumber \\
    &\lesssim \rho_{\widetilde e}H^{-1}|\Kout|^{-1/2}
      \|p_k\|_{L^2(A)} \nonumber \\
    &\lesssim \delta_{\lowH} H^{-1}\|p_k\|_{L^2(A)} .
\end{align}
For fixed $k$, the scaled edge and cell test polynomials have uniformly bounded $L^\infty$ norms on $\widetilde e$ and $\Kout$, respectively, with bounds independent of the grid sizes and the individual aggregates. Inserting \eqref{eq:p_minus_p} into \eqref{eq:agg-pk-edge-remainder} and using \eqref{eq:total_project_length}, together with the uniform \(L^\infty\) bounds for the scaled test polynomials, we obtain
\begin{align}
    |R_{e,j}(p_k)|
    &\le C\delta_{\lowH} H^{-1}\|p_k\|_{L^2(A)}
    \int_{\widetilde e}|\mathrm d s_e| \notag\\
    &\le C M_{\mathrm{proj}}\delta_{\lowH} H^{-1}
    \|p_k\|_{L^2(A)} . \notag
\end{align}

It remains to estimate the cell moments.  Set
\[
    S_A:= \Kout \setminus \Kin.
\]
The geometric assumptions imply
\[
    A\mathbin{\triangle}K \subset S_A,
    \qquad |S_A|\le C\delta_{\lowH} H^2,
\]
where
\[
    A\triangle K:=(A\setminus K)\cup(K\setminus A)
\]
denotes the symmetric difference of \(A\) and \(K\). Combining this estimate with \eqref{eq:polynomial-extension-A} gives
\begin{equation}
    \|p_k\|_{L^2(S_A)}^2
    \le |S_A|\,\|p_k\|_{L^\infty(\Kout)}^2
    \le C\delta_{\lowH} H^2 H^{-2}
    \|p_k\|_{L^2(\Kout)}^2
    \le C\delta_{\lowH}\|p_k\|_{L^2(A)}^2 .
    \notag
\end{equation}
With the uniform \(L^\infty\) bounds for the scaled test polynomials, the cell moment remainder
\[
    R_{A,j}(p_k):=\DoF_{A,j}(p_k)-\DoF_{K,j}^0(p_k)
\]
satisfies
\begin{align}
    |R_{A,j}(p_k)|
    &\le C H^{-2}|S_A|^{1/2}
      \|p_k\|_{L^2(S_A)} \nonumber \\
    &\le C\delta_{\lowH} H^{-1}\|p_k\|_{L^2(A)} .
      \label{eq:agg-pk-cell-remainder-estimate}
\end{align}

Combining the vertex, edge, and cell remainder estimates therefore gives
\begin{equation}
    \|\mathcal D_A(p_k)-\mathcal D_0(p_k)\|_{\ell^2}
    \le C_{\mathrm{pert}}\delta_{\lowH} H^{-1}\|p_k\|_{L^2(A)}.
    \label{eq:agg-pk-dof-perturbation}
\end{equation}
Together with \eqref{eq:agg-pk-straight-stability} we have the lower bound
\begin{align*}
    \|\mathcal D_A(p_k)\|_{\ell^2}
    &\ge \|\mathcal D_0(p_k)\|_{\ell^2}-\|\mathcal D_A(p_k) - \mathcal D_0(p_k)\|_{\ell^2} \\
    &\ge (c_0-C_{\mathrm{pert}}\delta_{\lowH})H^{-1}\|p_k\|_{L^2(A)}.
\end{align*}
Choose $\delta_{\rm dof}>0$ sufficiently small that $C_{\mathrm{pert}}\delta_{\rm dof}\le c_0/2$, and set $c_*:=c_0/2$. The upper bound follows in the same way, taking $C_*:=C_0+C_{\mathrm{pert}}\delta_{\rm dof}$ proves \eqref{eq:agg-pk-stable-unisolvence} and completes the proof.
\end{proof}

With unisolvence established, we now introduce the local polynomial basis associated with these degrees of freedom. Let $N_k=\dim \mathbb P_k(A)$, and enumerate the vertex, virtual edge, and cell degrees of freedom \eqref{eq:agg-pk-vertex-dof}--\eqref{eq:agg-pk-cell-dof} as $\{\DoF_{A,i}\}_{i=1}^{N_k}$. The preceding theorem guarantees the existence of a unique basis $\{\phi_j\}_{j=1}^{N_k}$ of $\mathbb P_k(A)$ satisfying
\[
  \DoF_{A,i}(\phi_j)=\delta_{ij},
  \qquad i,j=1,\ldots,N_k.
\]
Thus, every polynomial $p_k\in \mathbb P_k(A)$ can be expressed in this basis using its degrees of freedom as coefficients:
\[
  p_k=\sum_{j=1}^{N_k}\DoF_{A,j} (p_k)\,\phi_j.
\]

The global aggregated scalar space is obtained by requiring the vertex values and edge moments to be single valued, while leaving the cell moments local. Specifically, we define
\begin{equation}
  \label{eq:VH_agg}
  V_{\lowH}^{\mathrm{ag}}
  :=
  \left\{
    v_{\lowH}\in L^2(\Omega):
    \begin{array}{ll}
      v_{\lowH}|_A\in \mathbb P_k(A),
      &
        \text{for every }A\in\mathcal A_{\lowH}^{\mathrm{ag}},
      \\[6pt]
      (v_{\lowH}|_A)(a)=(v_{\lowH}|_{A'})(a),
      &
        \begin{array}{@{}l@{}}
          \text{for every macro vertex }a\text{ shared}\\
          \text{by }A\text{ and }A',
        \end{array}
      \\[10pt]
      \DoF_{\tilde e,j}(v_{\lowH}|_A)
      =
      \DoF_{\tilde e,j}(v_{\lowH}|_{A'}),
      &
        \begin{array}{@{}l@{}}
          \text{for every virtual edge }\widetilde e\text{ shared} \\
          \text{by }A\text{ and }A', j=1,\ldots,k-1
        \end{array}
    \end{array}
  \right\}.
\end{equation}

We use $\nabla_{\lowH}$ for differentiation elementwise on $\mathcal A_{\lowH}^{\mathrm{ag}}$. For a scalar function $v$ and a vector field $\boldsymbol q$ with the required elementwise regularity, we set
\[
  (\nabla_{\lowH}v)|_A:=\nabla(v|_A),
  \qquad
  (\nabla_{\lowH}\cdot\boldsymbol q)|_A
  :=\nabla\cdot(\boldsymbol q|_A),
  \qquad A\in\mathcal A_{\lowH}^{\mathrm{ag}}.
\]
On globally $H^1$ functions, $\nabla_{\lowH}$ agrees with the weak gradient.

For each interior virtual edge $\widetilde e$, we fix an ordering of its two adjacent aggregates, denoted by \(A^+\) and \(A^-\). Let $\widetilde{\boldsymbol n}_{e} $ be the piecewise constant unit normal determined by the orientation convention for $A^+$. We write $\ntilde$ for $\widetilde {\boldsymbol n}_{e}$ in integrals over $\widetilde e$.  For $v_{\lowH}\in V_{\lowH}^{\mathrm{ag}}$, we define
\[
  \jump{v_{\lowH}}_{\widetilde e}
  :=v_{\lowH}^+-v_{\lowH}^-,
  \qquad
  \average{\kappa\nabla_{\lowH}v_{\lowH}\cdot \ntilde}_{\widetilde e}
  :=\frac12\left(
    \kappa^+\nabla v_{\lowH}^+\cdot \ntilde
    +\kappa^-\nabla v_{\lowH}^-\cdot \ntilde
  \right),
\]
where $v_{\lowH}^\pm=v_{\lowH}|_{A^\pm}$. On each boundary virtual edge $\widetilde e\in\mathcal{E}_{\lowH}^{\mathrm{ag},\partial}$, we take $\ntilde$ to be the outward unit normal to $\Omega$ on each constituent segment and use
\[
  \jump{v_{\lowH}}_{\widetilde e}:=v_{\lowH},
  \qquad
  \average{\kappa\nabla_{\lowH}v_{\lowH}\cdot \ntilde}_{\widetilde e}
  :=\kappa\nabla_{\lowH}v_{\lowH}\cdot \ntilde.
\]
We use the same conventions for other functions whose required traces are well defined.

For each virtual edge $\widetilde e$, define the diffusion weight by
\[
  \kappa_{\widetilde e}
  :=
\begin{cases}
    \max\{\kappa|_{A^+},\kappa|_{A^-}\},
      & \text{if } \widetilde e \in \mathcal{E}_{\lowH}^{\mathrm{ag},\circ}, \\
    \kappa|_A,
      & \text{if } \widetilde e \in \mathcal{E}_{\lowH}^{\mathrm{ag},\partial}.
\end{cases}
\]
For a sufficiently large penalty parameter $\eta>0$, we define the symmetric interior penalty bilinear form
\begin{equation}
\label{eq:ah_agg}
\begin{aligned}
a_{\lowH}^{\mathrm{ag}}(u_{\lowH},v_{\lowH})
:={}&
\sum_{A\in\mathcal A_{\lowH}^{\ag} }
(\kappa\nabla_{\lowH}u_{\lowH},\nabla_{\lowH}v_{\lowH})
-
\sum_{\widetilde e\in\mathcal E_{\lowH}^{\mathrm{ag}}}
\bigl\langle
  \average{\kappa\nabla_{\lowH}u_{\lowH}\cdot \ntilde},
  \jump{v_{\lowH}}
\bigr\rangle_{\widetilde e}
\\
&-
\sum_{\widetilde e\in\mathcal E_{\lowH}^{\mathrm{ag}}}
\bigl\langle
  \average{\kappa\nabla_{\lowH}v_{\lowH}\cdot \ntilde},
  \jump{u_{\lowH}}
\bigr\rangle_{\widetilde e}
+
\sum_{\widetilde e\in\mathcal E_{\lowH}^{\mathrm{ag}}}
\frac{\eta\kappa_{\widetilde e} }{H}
\bigl\langle\jump{u_{\lowH}},\jump{v_{\lowH}}\bigr\rangle_{\widetilde e},
\end{aligned}
\end{equation}
and the linear functional
\[
\begin{aligned}
F_{\lowH}^{\mathrm{ag}}(v_{\lowH})
:={}&
(f,v_{\lowH})_\Omega
-
\sum_{\widetilde e\in\mathcal E_{\lowH}^{\mathrm{ag},\partial}}
\bigl\langle
  \kappa\nabla_{\lowH}v_{\lowH}\cdot \ntilde,g_D
\bigr\rangle_{\widetilde e}
\\
&+
\sum_{\widetilde e\in\mathcal E_{\lowH}^{\mathrm{ag},\partial}}
\frac{\eta\kappa_{\widetilde e}}{H}
\bigl\langle g_D,v_{\lowH}\bigr\rangle_{\widetilde e}.
\end{aligned}
\]
The aggregated finite element discretization is then defined as follows:  find $u_{\lowH}\in V_{\lowH}^{\mathrm{ag}}$ such that
\begin{equation}
\label{eq:agg-method}
  a_{\lowH}^{\mathrm{ag}}(u_{\lowH},v_{\lowH})
  =F_{\lowH}^{\mathrm{ag}}(v_{\lowH}),
  \qquad\forall v_{\lowH}\in V_{\lowH}^{\mathrm{ag}}.
\end{equation}

\subsection{Stability and convergence analysis}

Throughout this subsection, the polynomial degree $k\ge1$ is fixed. We use the energy norm
\[
  \|v\|_{\mathrm{DG},H}^2
  :=
  \sum_{A\in\mathcal A_{\lowH}^{\ag}}
  \|\kappa^{1/2}\nabla_{\lowH}v\|_{L^2(A)}^2
  +
  \sum_{\widetilde e\in\mathcal E_{\lowH}^{\mathrm{ag}}}
  \frac{\eta\kappa_{\widetilde e}}{H}
  \|\jump{v}\|_{L^2(\widetilde e)}^2,
\]
for functions in $V_{\lowH}^{\mathrm{ag}}$. To extend the continuity estimate to functions not necessarily belonging to the discrete space, we introduce the augmented norm
\[
  \|v\|_{\mathrm{DG},*}^2
  :=
  \|v\|_{\mathrm{DG},H}^2
  +
  \sum_{\widetilde e\in\mathcal E_{\lowH}^{\mathrm{ag}}}
  \frac{H}{\eta\kappa_{\widetilde e}}
  \left\|
    \average{\kappa\nabla_{\lowH}v\cdot \ntilde}
  \right\|_{L^2(\widetilde e)}^2.
\]

For each $\widetilde e\in\mathcal E_{\lowH}^{\mathrm{ag}}$, let $\omega_{\widetilde e}$ be the union of its associated aggregates. Applying \eqref{eq:agg-polynomial-trace}, we obtain
\begin{equation}
\label{eq:agg-inverse-flux-trace}
  \left\|
    \average{\kappa\nabla_{\lowH}v_{\lowH}\cdot \ntilde}
  \right\|_{L^2(\widetilde e)}^2
  \le
  C_{\mathrm{tr}}
  \frac{\kappa_{\widetilde e}}{H}
  \|\kappa^{1/2}\nabla_{\lowH}v_{\lowH}\|_{L^2(\omega_{\widetilde e})}^2,
  \qquad\forall v_{\lowH}\in V_{\lowH}^{\mathrm{ag}},
\end{equation}
where $C_{\mathrm{tr}}$ depends on $k$. Consequently, there is a threshold $\eta_0(k)>0$ such that, for $\eta\ge\eta_0(k)$,
\begin{align}
  a_{\lowH}^{\mathrm{ag}}(v_{\lowH},v_{\lowH})
  &\ge c_{\mathrm{stab}}\|v_{\lowH}\|_{\mathrm{DG},H}^2,
  &&\forall v_{\lowH}\in V_{\lowH}^{\mathrm{ag}},
  \label{eq:agg-coercivity}
  \\
  |a_{\lowH}^{\mathrm{ag}}(w,v_{\lowH})|
  &\le C_{\mathrm{cont}}
    \|w\|_{\mathrm{DG},*}\|v_{\lowH}\|_{\mathrm{DG},H},
  &&\forall v_{\lowH}\in V_{\lowH}^{\mathrm{ag}},
  \label{eq:agg-continuity}
\end{align}
where the second estimate holds whenever $w$ has the required traces and finite augmented norm. To see this, the inverse flux trace estimate \eqref{eq:agg-inverse-flux-trace}, the bounded overlap of $\omega_{\widetilde e}$, and Young's inequality allow the flux--jump couplings to be absorbed into the volume and penalty terms. The continuity estimate follows from weighted Cauchy--Schwarz, using \eqref{eq:agg-inverse-flux-trace} for the flux of $v_{\lowH}$. With coercivity and continuity, the discrete problem has a unique solution.

Let $\mathcal I_{\lowH}^{\mathrm{ag}}$ denote the canonical interpolation operator into $V_{\lowH}^{\mathrm{ag}}$, defined by matching the vertex values, virtual edge moments, and cell moments \eqref{eq:agg-pk-vertex-dof}-\eqref{eq:agg-pk-cell-dof}. We next establish its approximation properties.
\begin{lemmaa}\label{lem:agg-interpolation}
Under the assumptions of Theorem \ref{thm:agg-pk-stable-unisolvence}, let $A\in\mathcal A_{\lowH}^{\mathrm{ag}}$ and denote by $p_k\in\mathbb P_k(\Kout)$ the polynomial continuation of $(\mathcal I_{\lowH}^{\mathrm{ag}}u)|_A$. If $u\in H^{s+1}(\Kout)$ for some $1\le s\le k$, then
\begin{equation}
\label{eq:agg-interpolation-estimate}
  |u-p_k|_{H^j(\Kout)}
  \le
  C H_A^{s+1-j}|u|_{H^{s+1}(\Kout)},
  \qquad j=0,1,2.
\end{equation}
The constant $C$ may depend on $k$, $s$, and the admissibility constants, but is independent of the grid sizes and the particular admissible aggregate configuration.
\end{lemmaa}
\begin{proof}
The same degree of freedom bounds used in the unisolvence proof give
\begin{equation*}
  \|\mathcal D_A(v)\|_{\ell^2}
  \le C\|v\|_{L^\infty(\Kout)},  \qquad \text{for } v \in H^2(\Kout).
\end{equation*}
Sobolev embedding and scaling therefore yield
\[
  H_A\|\mathcal D_A(v)\|_{\ell^2}
  \le
  C\sum_{m=0}^2 H_A^m|v|_{H^m(\Kout)}.
\]
Choose $q_k \in\mathbb P_k(\Kout)$ satisfying the standard polynomial approximation estimate
\[
  \sum_{m=0}^2 H_A^m|u-q_k|_{H^m(\Kout)}
  \le
  C H_A^{s+1}|u|_{H^{s+1}(\Kout)}.
\]
The interpolation conditions give $\mathcal D_A(p_k-q_k)=\mathcal D_A(u-q_k)$. Uniform unisolvence, polynomial norm equivalence between $A$ and $\Kout$, and inverse estimates then imply
\[
\begin{aligned}
  \sum_{j=0}^2 H_A^j|p_k-q_k|_{H^j(\Kout)}
  &\le C H_A\|\mathcal D_A(p_k-q_k)\|_{\ell^2}\\[-12pt]
  &\le C H_A\|\mathcal D_A(u-q_k)\|_{\ell^2}\\
  &\le C H_A^{s+1}|u|_{H^{s+1}(\Kout)}.
\end{aligned}
\]
Combining the last two estimates with the triangle inequality proves \eqref{eq:agg-interpolation-estimate}.
\end{proof}

\begin{theorem}\label{thm:agg-energy-convergence}
Let $\mathcal A_{\lowH}^{\mathrm{ag}}$ be an aggregate grid satisfying the admissibility assumptions (G1)--(G4) and the smallness conditions \eqref{eq:fan-delta-small} and \eqref{eq:fan-edge-short}.  
Let $u\in H^{s+1}(\Omega)$ be the solution of the Poisson problem \eqref{eq:poisson} and let $u_{\lowH}$ solve \eqref{eq:agg-method}, where $1\le s\le k$. Assume that $\eta\ge\eta_0(k)$. Then
\begin{equation}
\label{eq:agg-energy-convergence}
  \|u-u_{\lowH}\|_{\mathrm{DG},H}
  \le
  C H^s |u|_{H^{s+1}(\Omega)} .
\end{equation}
The constant $C$ may depend on $k$, $s$, the admissibility constants, and the penalty parameter, but is independent of the grid sizes and the particular admissible aggregate configuration.
\end{theorem}

\begin{proof}
Set $u_I:=\mathcal I_{\lowH}^{\mathrm{ag}}u$. For each aggregate $A=A_K$, let $p_k$ be the polynomial continuation of $u_I|_A$ to $\Kout$. Lemma~\ref{lem:agg-interpolation} gives the required \(H^j(\Kout)\) estimates, \(j=0,1,2\), for \(u-p_k\). Applying Theorem~\ref{thm:agg-trace-estimate} to \(u-p_k\) and componentwise to \(\nabla(u-p_k)\) yields the jump and flux estimates, respectively, and we obtain
\[
  \|u-u_I\|_{\mathrm{DG},*}
  \le
  C\left(
    \sum_{A \in\mathcal A_{\lowH}^{\mathrm{ag}}}
    H_A^{2s}|u|_{H^{s+1}(\Kout)}^2
  \right)^{1/2}.
\]

By coercivity, Galerkin orthogonality, and continuity,
\[
\begin{aligned}
  c_{\mathrm{stab}}
  \|u_I-u_{\lowH}\|_{\mathrm{DG},H}^2
  &\le
  a_{\lowH}^{\mathrm{ag}}(u_I-u_{\lowH},u_I-u_{\lowH})
  \\
  &=a_{\lowH}^{\mathrm{ag}}(u_I-u,u_I-u_{\lowH})
  \\
  &\le
  C_{\mathrm{cont}}
  \|u-u_I\|_{\mathrm{DG},*}
  \|u_I-u_{\lowH}\|_{\mathrm{DG},H}.
\end{aligned}
\]
The assertion follows from the triangle inequality.
\end{proof}

\section{Two level auxiliary space preconditioning}
\label{sec:two-level-pc}

We construct a two level preconditioner within the auxiliary space framework~\cite{Xu1996Auxiliary,ToselliWidlund2005,Brenner1996NonconformingSchwarz}. We present the aggregated auxiliary grid algorithm, construct the \(H\) scale stable conforming transfer and aggregate projection, and establish the stable decomposition and smoother stability needed for the convergence analysis.

Let \(V_h^{\mathrm{cf}}\subset H_0^1(\Omega)\) be the conforming fine grid Lagrange space, where the superscript \(\mathrm{cf}\) indicates conformity.  Let \(A_h\) be its stiffness matrix and define the fine energy by
\begin{equation}
  a_h(u_h,v_h)
  :=\sum_{T\in\mathcal T_h}
       (\kappa\nabla_{h} u_h,\nabla_{h} v_h)_T,
  \qquad u_h,v_h\in V_h^{\mathrm{cf}},
  \label{eq:pc-fine-conf-form}
\end{equation}
\[
  \|v_h\|_{A_h}^2:=a_h(v_h,v_h).
\]
The auxiliary space is the aggregated scalar space \(V_{\lowH}^{\mathrm{ag}}\) defined in \eqref{eq:VH_agg} on the aggregated grid \(\mathcal A_{\lowH}^{\mathrm{ag}}\). The coarse matrix is not defined by the inherited Galerkin matrix \(P_h^TA_hP_h\) for some transfer matrix $P_h$. Instead, we use the natural aggregated SIPG/IPDG coarse matrix
\[
  (A_{\lowH}^{\mathrm{ag}})_{ij}
  := a_{\lowH}^{\mathrm{ag}}(\Phi_j,\Phi_i),
\]
where $\{\Phi_i\}$ is a basis of $V_{\lowH}^{\mathrm{ag}}$ and $a_{\lowH}^{\mathrm{ag}}$ is the bilinear form defined in \eqref{eq:ah_agg}.

\subsection{Aggregated auxiliary grid algorithm}

Let \(P_h:V_{\lowH}^{\mathrm{ag}}\to V_h^{\mathrm{cf}}\) be the \(H\) scale conforming transfer operator constructed in the next subsection. The preconditioner combines an overlapping fine grid block smoother with a coarse correction on the aggregated space.

\emph{Overlapping fine grid blocks.} For each aggregate $A\in\mathcal A_{\lowH}^{\mathrm{ag}}$, let $\omegaAPU$ denote the patch obtained by successively adding layers of neighboring fine elements to $A$. Here, two fine elements are called neighbors if they share an edge or a vertex. The number of layers is chosen so that the geometric overlap thickness $\ell_{\mathrm{ov}}$ satisfies
\begin{equation}
  \label{eq:pc-block-overlap}
  c_{\mathrm{ov}} H
  \le \ell_{\mathrm{ov}}
  \le C_{\mathrm{ov}} H,
\end{equation}
for fixed constants independent of the grid sizes. The upper bound limits the patch enlargement to a fixed fraction of the aggregate size, the lower bound ensures the overlap thickness remains proportional to $H$.

Let \(\{\phi_A\}_{A\in\mathcal A_{\lowH}^{\mathrm{ag}}}\) be a partition of unity associated with the overlapping fine grid patches \(\{\omegaAPU\}\), with \(\phi_A\in W^{1,\infty}(\Omega)\), satisfying
\begin{equation}
\begin{gathered}
  0\le\phi_A\le1,
  \qquad
  \sum_A\phi_A=1
  \quad\text{in }\Omega,
  \\
  \operatorname{supp}_{\Omega}\phi_A
  \subset\overline{\omegaAPU},
  \qquad
  \|\nabla\phi_A\|_{L^\infty(\Omega)}
  \le C_{\mathrm{pu}}H^{-1}.
\end{gathered}
\label{eq:pc-common-pu}
\end{equation}
Here \(C_{\mathrm{pu}}\) is independent of the grid sizes. We use this partition of unity in both the overlapping smoother and the transfer reconstruction.

Define the local fine grid space
\[
  V_{h,A}
  :=
  \left\{
    z_h\in V_h^{\mathrm{cf}}:
    \operatorname{supp}z_h
    \subseteq\overline{\omega_A^\mathrm{ov}}
  \right\}.
\]
Let \(R_A\) be the restriction to the fine degrees of freedom spanning \(V_{h,A}\), and set
\[
  A_{h,A}:=R_AA_hR_A^T.
\]

For smoothing, we use an undamped multiplicative Schwarz sweep. Fix an ordering $\mathcal A_{\lowH}^{\mathrm{ag}}=\{A_1,\ldots,A_N\}$ and define
\[
  B_i:=R_{A_i}^T A_{h,A_i}^{-1}R_{A_i},
  \qquad i=1,\ldots,N.
\]
For a fine grid residual vector $r_h$, define $S_hr_h$ by
\begin{equation}
  \begin{aligned}
    z^{(0)}&:=0,\\
    z^{(i)}
    &:=z^{(i-1)}
      +B_i\bigl(r_h-A_hz^{(i-1)}\bigr),
      \qquad i=1,\ldots,N,\\
    S_hr_h&:=z^{(N)}.
  \end{aligned}
  \label{eq:pc-smoother}
\end{equation}
The two level cycle consists of a forward Schwarz sweep, a coarse correction, and a backward Schwarz sweep in the reverse ordering. The backward sweep corresponds to $S_h^T$, and the residual is updated after every local and coarse correction. The algorithm is presented in Algorithm~\ref{alg:two-level-ag-pc}.

\begin{algorithm}[htbp]
\caption{Symmetric multiplicative aggregated auxiliary grid preconditioner}
\label{alg:two-level-ag-pc}
\begin{algorithmic}[1]
\Require residual \(r_h\), fine grid matrix \(A_h\),
         smoother \(S_h\), transfer \(P_h\),
         coarse matrix \(A_{\lowH}^{\mathrm{ag}}\)
\Ensure correction \(y_h\)
\State \(y_h\gets S_hr_h\) \Comment{Presmoothing}
\State \(\rho_h\gets r_h-A_hy_h\)
\State solve \(A_{\lowH}^{\mathrm{ag}}y_{\lowH}=P_h^T\rho_h\)
\State \(y_h\gets y_h+P_hy_{\lowH}\) \Comment{Coarse correction}
\State \(\rho_h\gets r_h-A_hy_h\)
\State \(y_h\gets y_h+S_h^T\rho_h\) \Comment{Postsmoothing}
\State \Return \(y_h\)
\end{algorithmic}
\end{algorithm}

The coarse matrix \(A_{\lowH}^{\mathrm{ag}}\) is assembled directly on the nonconforming aggregated space, while \(P_h\) transfers the coarse correction to the conforming fine grid space. In general,
\[
  A_{\lowH}^{\mathrm{ag}}\neq P_h^TA_hP_h.
\]

The next two subsections establish the stable transfer and aggregate projection estimates used in the subsequent convergence analysis.

\subsection{Stable coarse to fine transfer}

  We first introduce notation for the overlapping patches and the boundary layer involved in the transfer reconstruction.
  For each $K_0\in\mathcal T_H$, let
  \[
    \mathcal N(K_0)
    :=
    \{K\in\mathcal T_H:
    \overline K\cap\overline K_0\ne\varnothing\}
  \]
  be the vertex neighborhood of $K_0$.  For the corresponding aggregate $A_0:=A_{K_0}$, define
  \[
    \mathcal N(A_0)
    :=
    \{A_K:K\in\mathcal N(K_0)\}.
  \]
  Thus, $\mathcal N(A_0)$ consists of the aggregates associated with coarse elements sharing at least one vertex with $K_0$.

  For homogeneous Dirichlet boundary conditions, set
  \[
    \rho_{\lowH}:=c_{\mathrm{bdry}}H,
    \qquad
    \Omega_{\partial,H}
    :=\{x\in\Omega:
    \operatorname{dist}(x,\partial\Omega)<\rho_{\lowH}\},
  \]
  where $c_{\mathrm{bdry}}$ is a constant independent of grid size, and define the cutoff function
  \[
    \theta_{\lowH}(x)
    :=\min\!\left\{1,
      \frac{\operatorname{dist}(x,\partial\Omega)}
      {\rho_{\lowH}}\right\}.
  \]
  Then $\theta_{\lowH}$ has zero trace on $\partial\Omega$,
  equals one outside $\Omega_{\partial,H}$, and satisfies
  $\|\nabla\theta_{\lowH}\|_{L^\infty(\Omega)}
  \lesssim H^{-1}$.

  For each $A\in\mathcal N(A_0)$, define the \emph{overlap region} and its portion in the boundary layer by
  \begin{equation}
    \label{eq:pc-overlap-regions}
    D_{A_0,A}:=A_0\cap\omegaAPU,
    \qquad
    D_{A_0,A}^{\partial}
    :=D_{A_0,A}\cap\Omega_{\partial,H}.
  \end{equation}
We will show below that the overlap regions for $A\ne A_0$ and the boundary layer portions can be localized within extended strips associated with nearby coarse edges.  For each coarse edge $e$, define its extended strip of half width $\rho>0$ by
  \begin{equation}
    \label{eq:pc-extended-strip}
    \widehat{\mathcal S}_e(\rho)
    :=
    \left\{
      \boldsymbol a_e
      +s\boldsymbol t_e
      +t\boldsymbol n_e
      :
      -\rho<s<|e|+\rho,\quad |t|<\rho
    \right\}.
  \end{equation}
  Throughout this section, the strip half widths are chosen to satisfy
  \begin{equation}
    \label{eq:strip-condition}
    \rho_{\widetilde e}<\rho\le |e|.
  \end{equation}
  Thus $\widetilde e \in \widehat{\mathcal S}_e(\rho)$.

  Let $C_{\mathrm{rad}}\ge 1$ be a uniform upper bound for
  $\operatorname{diam}(K)/r_K$, which exists by shape regularity. For
  $x\in A_K$, the outer envelope inclusion gives
  $x=\boldsymbol c_K+(1+\rho_A/r_K)(y-\boldsymbol c_K)$ for some $y\in K$,
  where $\boldsymbol c_K$ is the incenter of $K$. Since
  $\rho_A\le\delta_{\lowH}H$, it follows that
  \[
    \operatorname{dist}(x,K)
    \le |x-y|
    =\frac{\rho_A}{r_K}|y-\boldsymbol c_K|
    \le C_{\mathrm{rad}}\delta_{\lowH}H.
  \]

  To ensure the containment of the overlap regions for $A\ne A_0$ in the associated extended strips, we need to choose an appropriate half width $\rho$.  Let $c_{\mathrm{edge}},c_{\mathrm{alt}}>0$ be uniform constants such that every coarse edge has length at least $c_{\mathrm{edge}}H$ and every coarse triangle has minimum altitude at least $c_{\mathrm{alt}}H$.  We assume that every interior coarse edge has at least one interior endpoint and choose fixed positive constants $C_{\mathrm{ov}}$ and $c_{\mathrm{bdry}}$, independent of the grid sizes, such that
  \begin{equation}
    \label{eq:pc-geometric-smallness}
    \max\left\{
      C_{\mathrm{ov}}+2C_{\mathrm{rad}}\delta_{\lowH},\,
      c_{\mathrm{bdry}}+C_{\mathrm{rad}}\delta_{\lowH}
    \right\}
    <c_{\mathrm{alt}}c_{\mathrm{edge}}.
  \end{equation}
Under this condition, the uniform choice $\rho=c_{\mathrm{edge}}H$ satisfies \eqref{eq:strip-condition} for every coarse edge $e$. The geometric motivation for this choice will become clear in the following lemma. In what follows, we write
  \[
    \widehat{\mathcal S}_e
    :=\widehat{\mathcal S}_e(c_{\mathrm{edge}}H).
  \]

  The following lemma establishes the geometric localization properties of the overlapping patches and the boundary layer used in the transfer reconstruction.
\begin{lemmaa}
  \label{lem:pc-geometric-localization}
  Assume that the geometric admissibility assumptions \textup{(G1)--(G4)} and the geometric condition \eqref{eq:pc-geometric-smallness} hold.  Then, for every $A_0\in\mathcal A_{\lowH}^{\mathrm{ag}}$, the following properties hold.
  \begin{enumerate}
    \item[(i)]
    For every $A\in\mathcal A_{\lowH}^{\mathrm{ag}}$,
    \[
      \phi_A|_{A_0}\not\equiv 0
      \quad\Longrightarrow\quad
      A\in\mathcal N(A_0).
    \]

    \item[(ii)]
    If $A_0\cap\Omega_{\partial,H}\ne\varnothing$, then
    $\mathcal N(A_0)$ contains an aggregate with a
    Dirichlet boundary virtual edge.

  \item[(iii)] For every $A\in\mathcal N(A_0)\setminus\{A_0\}$ with $D_{A_0,A}\ne\varnothing$, there exists a chain of edge-adjacent aggregates
    \[
      A_0=B_0,B_1,\ldots,B_m=A,
      \qquad m\lesssim 1,
    \]
    such that the associated interface strips satisfy
    \begin{equation}
      \label{eq:containment}
      D_{A_0,A}
      \subset
      \widehat{\mathcal S}_{e_j},
      \qquad j=1,\ldots,m.
    \end{equation}

  \item[(iv)] For every $A\in\mathcal N(A_0)$ with $D_{A_0,A}^{\partial}\ne\varnothing$, there exists an aggregate $B\in\mathcal N(A_0)$ with a Dirichlet boundary virtual edge $\widetilde e_B$ and a chain of edge-adjacent aggregates
    \[
      A_0=B^{(0)},B^{(1)},\ldots,B^{(n)}=B,
      \qquad n\lesssim 1,
    \]
    such that the associated interface and boundary strips
    satisfy
    \[
      \begin{aligned}
        D_{A_0,A}^{\partial}
        &\subset \widehat{\mathcal S}_{e_j},
        && j=1,\ldots,n,\\
        D_{A_0,A}^{\partial}
        &\subset \widehat{\mathcal S}_{e_B}.
      \end{aligned}
    \]
  \end{enumerate}
  Here $\widetilde e_j$ denotes the virtual edge shared by $B_{j-1}$ and $B_j$ in \textup{(iii)}, or by $B^{(j-1)}$ and $B^{(j)}$ in \textup{(iv)}.  The edges $e_j$ and $e_B$ are the straight coarse edges corresponding to $\widetilde e_j$ and $\widetilde e_B$, respectively.
\end{lemmaa}

The geometric idea behind the lemma is simple.  When the coarse triangles $K_0$ and $K$ share an edge, the overlap region $D_{A_0,A}$ is localized near that edge.  When they share only a vertex, $D_{A_0,A}$ is localized near that vertex, and the two aggregates can be connected by a chain of edge adjacent aggregates around the common vertex.  Since each extended strip $\widehat{\mathcal S}_{e_j}$ extends beyond both endpoints of its corresponding edge, a neighborhood of the common vertex containing $D_{A_0,A}$ can be included in all interface strips along the chain.

For $A_0=A_{K_0}$ and $A=A_K$, the outer-envelope estimate and
\eqref{eq:pc-block-overlap} show that any point in
$\overline{A_0}\cap\overline{\omegaAPU}$ lies within distances
$C_{\mathrm{rad}}\delta_{\lowH}H$ and
$(C_{\mathrm{ov}}+C_{\mathrm{rad}}\delta_{\lowH})H$ of $K_0$ and $K$,
respectively. Using these distance estimates together with the minimum altitude bound and \eqref{eq:pc-geometric-smallness}, one can show that $K_0$ and $K$ share either an edge or a vertex.  For $K_0\ne K$, every straight interface edge $e_j$ along the chosen chain contains $\overline K_0\cap\overline K$.  Thus, the distance from any point $x\in D_{A_0,A}$ to $e_j$ is bounded by its distance to the common edge or vertex of $K_0$ and $K$.  The minimum altitude bound further controls the latter distance in terms of the overlap thickness and the geometric deviation, while \eqref{eq:pc-geometric-smallness} ensures that this bound is strictly smaller than the strip half width.  More precisely,
\[
  \operatorname{dist}(x,e_j)
  \le
  \operatorname{dist}(x,\overline K_0\cap\overline K)
  \le
  \frac{C_{\mathrm{ov}}+2C_{\mathrm{rad}}\delta_{\lowH}}{c_{\mathrm{alt}}}H
  <c_{\mathrm{edge}}H=\rho,
  \qquad x\in D_{A_0,A}.
\]
The desired containment \eqref{eq:containment} then follows directly from
the definition of the extended strips. The same argument applies to the
boundary layer, with $C_{\mathrm{ov}}+2C_{\mathrm{rad}}\delta_{\lowH}$
replaced by $c_{\mathrm{bdry}}+C_{\mathrm{rad}}\delta_{\lowH}$. The uniform
bound on the chain lengths follows from shape regularity. We omit the details.

Let
\[
  \Pi_h^{\mathrm{SZ}}:
  H_0^1(\Omega)\longrightarrow
  V_h^{\mathrm{cf}}\cap H_0^1(\Omega)
\]
be a Scott--Zhang projector satisfying
\begin{equation}
  \|\nabla_{h}\Pi_h^{\mathrm{SZ}}\psi\|_{L^2(\Omega)}
  \le C_I\|\nabla\psi\|_{L^2(\Omega)}
  \qquad\forall\psi\in H_0^1(\Omega),
  \label{eq:pc-conf-sz-stability}
\end{equation}
and
\[
  \Pi_h^{\mathrm{SZ}}v_h=v_h,
  \qquad
  \forall v_h\in V_h^{\mathrm{cf}}\cap H_0^1(\Omega).
\]

For \(w_A\in\mathbb P_k(A)\), let \(E_Aw_A\) denote its unique polynomial continuation to \(\mathbb R^2\). For $w_{\lowH}\in V_{\lowH}^{\mathrm{ag}}$, define the partition of unity reconstruction by
\begin{equation}
  \widetilde P_{\lowH} w_{\lowH}
  :=
  \sum_A \phi_A E_A(w_{\lowH}|_A).
  \label{eq:pc-reconstruction}
\end{equation}
Since $\theta_{\lowH}\widetilde P_{\lowH} w_{\lowH}\in H_0^1(\Omega)$, the coarse to fine transfer
\begin{equation}
  P_h w_{\lowH}
  :=
  \Pi_h^{\mathrm{SZ}}
  \bigl(\theta_{\lowH}\widetilde P_{\lowH} w_{\lowH}\bigr)
  \in V_h^{\mathrm{cf}}\cap H_0^1(\Omega)
  \label{eq:pc-prolongation}
\end{equation}
is well defined. The cutoff modifies the reconstruction only within a boundary layer of width comparable to $H$ and enforces zero boundary trace on the coarse correction.

\begin{lemmaa}\label{lem:pc-transfer-stability}
Assume that the geometric conditions \textup{(G1)}--\textup{(G4)} and the smallness conditions \eqref{eq:fan-delta-small}, \eqref{eq:fan-edge-short}, \eqref{eq:deviation_solvability} and \eqref{eq:pc-geometric-smallness} hold, and that the partition of unity satisfies \eqref{eq:pc-common-pu}. Then the transfer operator $P_h$ defined by \eqref{eq:pc-prolongation} satisfies
\begin{equation}
    a_h(P_hw_{\lowH},P_hw_{\lowH})
    \le
    C_P\,a_{\lowH}^{\mathrm{ag}}(w_{\lowH},w_{\lowH}),
    \qquad \forall w_{\lowH}\in V_{\lowH}^{\mathrm{ag}} .
    \label{eq:pc-transfer-stability}
\end{equation}
The constant \(C_P\) is independent of \(h\), \(H\), and \(H/h\).
\end{lemmaa}

\begin{proof}
We first decompose the reconstruction relative to a local reference polynomial, then estimate the resulting polynomial differences on patch overlaps and use these estimates to control both the reconstruction energy and its boundary layer \(L^2\) norm.

Write \(w_A:=w_{\lowH}|_A\). Since the partition functions active on \(A_0\) are indexed by \(\mathcal N(A_0)\) and sum to one, we have
\begin{equation}
  \label{eq:pc-reconstruction-reference}
  \widetilde P_{\lowH}w_{\lowH}
  =
  w_{A_0}
  +
  \sum_{A\in\mathcal N(A_0)}
  \phi_A
  \bigl(E_Aw_A-E_{A_0}w_{A_0}\bigr),
  \qquad\text{on }A_0.
\end{equation}
This identity separates the reference polynomial from the differences of polynomial continuations.

\emph{Differences of polynomial continuations on patch overlaps.} We estimate each neighboring difference on the overlap where it is needed, and then combine these estimates along a local aggregate chain.
For \(A\in\mathcal N(A_0)\setminus\{A_0\}\), let
\[
  A_0=B_0,B_1,\ldots,B_m=A,
  \qquad m\lesssim 1,
\]
be the local aggregate chain provided by
Lemma~\ref{lem:pc-geometric-localization}~(iii).
For two consecutive aggregates \(B_{j-1}\) and \(B_j\) in the chain, set
\[
r_j
:=E_{B_j}w_{B_j}-E_{B_{j-1}}w_{B_{j-1}}.
\]
Thus, \(r_j\) is the difference of the polynomial continuations from two adjacent aggregates sharing a virtual edge. Its trace on \(\widetilde e_j\) agrees with \(\jump{w_{\lowH}}\) up to sign. Using \(D_{A_0,A}\subset\widehat{\mathcal S}_{e_j}\), Lemma~\ref{lem:pc-edge-strip-friedrichs}, and the local polynomial continuation estimate \eqref{eq:polynomial-extension}, we obtain
\begin{equation}
  \label{eq:pc-extension-strip}
\begin{aligned}
  H^{-2}\|r_j\|_{L^2(D_{A_0,A})}^{2}
  &\le
  H^{-2}\|r_j\|_{L^2(\widehat{\mathcal S}_{e_j})}^{2}
  \\
  &\lesssim
  \frac{\rho_{e_j}^2}{H^2}
  \|\nabla r_j\|_{L^2(\widehat{\mathcal S}_{e_j})}^{2}
  +
  \frac{\rho_{e_j}}{H^2}
  \|\jump{w_{\lowH}}\|_{L^2(\widetilde e_j)}^{2}
  \\
  &\lesssim
  \|\nabla w_{B_{j-1}}\|_{L^2(B_{j-1})}^{2}
  +
  \|\nabla w_{B_j}\|_{L^2(B_j)}^{2}
  +
  H^{-1}\|\jump{w_{\lowH}}\|_{L^2(\widetilde e_j)}^{2}.
\end{aligned}
\end{equation}
Together with the telescoping identity
\[
  E_Aw_A-E_{A_0}w_{A_0}
  =
  \sum_{j=1}^{m}r_j
\]
we have
\begin{equation}
  \label{eq:pc-chain-differences}
\begin{aligned}
  H^{-2}
  \|E_Aw_A-E_{A_0}w_{A_0}\|_{L^2(D_{A_0,A})}^{2}
  & \le
  m\sum_{j=1}^{m}
  H^{-2}\|r_j\|_{L^2(D_{A_0,A})}^{2}
  \\
  & \lesssim
  \sum_{j=0}^{m}
  \|\nabla w_{B_j}\|_{L^2(B_j)}^{2}
  +
  \sum_{j=1}^{m}
  H^{-1}\|\jump{w_{\lowH}}\|_{L^2(\widetilde e_j)}^{2}.
\end{aligned}
\end{equation}
Summing over \(A_0\) and \(A\in\mathcal N(A_0)\), and using the bounded neighborhood cardinality and uniformly bounded size of the local neighborhoods and chains, yields
\begin{equation}
  \label{eq:pc-neighborhood-differences}
\begin{aligned}
  &H^{-2}\sum_{A_0}\sum_{A\in\mathcal N(A_0)}
  \|E_Aw_A-E_{A_0}w_{A_0}\|_{L^2(A_0 \,\cap\, \omegaAPU)}^{2}
  \\
  &\qquad\lesssim
  \sum_A\|\nabla w_A\|_{L^2(A)}^{2}
  +
  \sum_{\widetilde e\in\mathcal E_{\lowH}^{\mathrm{ag,\circ}}}
    H^{-1}\|\jump{w_{\lowH}}\|_{L^2(\widetilde e)}^{2} \\
  &\qquad \lesssim
  \|w_{\lowH}\|_{\mathrm{DG},H}^2.
\end{aligned}
\end{equation}
Thus, the neighborhood differences are controlled by the coarse DG energy.

\emph{Energy of the partition of unity reconstruction.} Differentiating \eqref{eq:pc-reconstruction-reference} and using \(\sum_{A\in\mathcal N(A_0)}\phi_A=1\), we obtain, almost everywhere on \(A_0\),
\[
  \nabla\widetilde P_{\lowH}w_{\lowH}
  =
  \sum_{A\in\mathcal N(A_0)}
  \phi_A\nabla E_Aw_A
  +
  \sum_{A\in\mathcal N(A_0)}
  \bigl(E_Aw_A-E_{A_0}w_{A_0}\bigr)\nabla\phi_A.
\]
The supports of the partition functions restrict the second sum to the overlaps \(A_0\cap\omegaAPU\). Using $\|\phi_A\|_{L^\infty(\Omega)}\lesssim1$, $\|\nabla\phi_A\|_{L^\infty(\Omega)}\lesssim H^{-1}$, the uniformly bounded overlap of their supports, summing over \(A_0\) and applying \eqref{eq:polynomial-extension} yields
\begin{equation}
  \label{eq:pc-transfer-product}
\begin{aligned}
  \|\nabla\widetilde P_{\lowH}w_{\lowH}\|_{L^2(\Omega)}^2
  \lesssim{}&
  \sum_A\|\nabla w_A\|_{L^2(A)}^2
  \\
  &+
  H^{-2}\sum_{A_0}\sum_{A\in\mathcal N(A_0)}
  \|E_Aw_A-E_{A_0}w_{A_0}\|_{L^2(A_0 \,\cap\, \omegaAPU)}^2.
\end{aligned}
\end{equation}
Combining this estimate with \eqref{eq:pc-neighborhood-differences}, we conclude that
\begin{equation}
  \label{eq:pc-reconstruction-energy}
  \|\nabla\widetilde P_{\lowH}w_{\lowH}\|_{L^2(\Omega)}^2
  \lesssim
  \|w_{\lowH}\|_{\mathrm{DG},H}^2.
\end{equation}

\emph{Boundary correction.} The product rule gives
\[
  \nabla(\theta_{\lowH}\widetilde P_{\lowH}w_{\lowH})
  =
  \theta_{\lowH}\nabla\widetilde P_{\lowH}w_{\lowH}
  +
  (\widetilde P_{\lowH}w_{\lowH})\nabla\theta_{\lowH},
  \qquad\text{a.e. in }\Omega.
\]
Since \(\theta_{\lowH}\) is constant outside the boundary layer \(\Omega_{\partial,H}\), the term \((\widetilde P_{\lowH}w_{\lowH})\nabla\theta_{\lowH}\) vanishes almost everywhere in \(\Omega\setminus\Omega_{\partial,H}\). Together with \(\|\nabla\theta_{\lowH}\|_{L^\infty(\Omega)}\lesssim H^{-1}\), this gives
\begin{equation}
  \label{eq:Ph_theta_decompose}
  \|\nabla(\theta_{\lowH}\widetilde P_{\lowH}w_{\lowH})\|_{L^2(\Omega)}^2
  \lesssim
  \|\nabla\widetilde P_{\lowH}w_{\lowH}\|_{L^2(\Omega)}^2
  +
  H^{-2}
  \|\widetilde P_{\lowH}w_{\lowH}\|_{L^2(\Omega_{\partial,H})}^2.
\end{equation}
The first term is already controlled by \eqref{eq:pc-reconstruction-energy}. To estimate the second, we combine the existing aggregate chains with additional chains connecting the reference aggregates to the Dirichlet boundary.

Using the nonnegativity and partition of unity properties of \(\{\phi_A\}\), together with their supports, we obtain
\[
  H^{-2}
  \|\widetilde P_{\lowH} w_{\lowH}\|_{L^2(\Omega_{\partial,H})}^2
  \le
  H^{-2}
  \sum_{A_0}\sum_{A\in\mathcal N(A_0)}
  \|E_Aw_A\|_{L^2(D_{A_0,A}^{\partial})}^2.
\]
For each $A\in\mathcal N(A_0)$ with $D_{A_0,A}^{\partial}\ne\varnothing$, by Lemma~\ref{lem:pc-geometric-localization}~(iv), we choose an aggregate $B\in\mathcal N(A_0)$ with a Dirichlet boundary virtual edge $\widetilde e_B$ and a local aggregate chain
\[
  A_0=B^{(0)},B^{(1)},\ldots,B^{(n)}=B,
  \qquad n\lesssim 1,
\]
such that $D_{A_0,A}^{\partial} \subset \widehat{\mathcal S}_{e_j}, j=1,\ldots,n$ and $ D_{A_0,A}^{\partial} \subset \widehat{\mathcal S}_{e_B}$.

On \(D_{A_0,A}^{\partial}\), we decompose
\[
  E_Aw_A
  =
  \bigl(E_Aw_A-E_{A_0}w_{A_0}\bigr)
  +
  \bigl(E_{A_0}w_{A_0}-E_Bw_B\bigr)
  +
  E_Bw_B.
\]
The first difference is controlled along the existing chain from \(A\) to \(A_0\), and the second along the additional chain from \(A_0\) to \(B\), using the argument leading to \eqref{eq:pc-chain-differences}. For the remaining term, applying Lemma~\ref{lem:pc-edge-strip-friedrichs} to the boundary strip yields
\[
  H^{-2}
  \|E_Bw_B\|_{L^2(D_{A_0,A}^{\partial})}^2
  \lesssim
  \|\nabla w_B\|_{L^2(B)}^2
  +
  H^{-1}\|w_B\|_{L^2(\widetilde e_B)}^2.
\]
Here the boundary trace \(w_B\) on \(\widetilde e_B\) is the corresponding DG boundary jump.

Summing these estimates over all nonempty overlaps, we obtain
\begin{equation}
  \label{eq:pc-transfer-boundary-layer}
\begin{aligned}
  H^{-2}
  \|\widetilde P_{\lowH}w_{\lowH}\|_{L^2(\Omega_{\partial,H})}^2
  &\lesssim
  \sum_A\|\nabla w_A\|_{L^2(A)}^2
  +
  \sum_{\widetilde e\in\mathcal E_{\lowH}^{\mathrm{ag}}}
  H^{-1}\|\jump{w_{\lowH}}\|_{L^2(\widetilde e)}^2
  \\
  &\lesssim
  \|w_{\lowH}\|_{\mathrm{DG},H}^2.
\end{aligned}
\end{equation}
Combining this bound with \eqref{eq:pc-reconstruction-energy} in the product rule estimate \eqref{eq:Ph_theta_decompose} gives
\begin{equation}
  \label{eq:pc-transfer-bound}
  \|\nabla(\theta_{\lowH}\widetilde P_{\lowH}w_{\lowH})\|_{L^2(\Omega)}^2
  \lesssim
  \|w_{\lowH}\|_{\mathrm{DG},H}^2.
\end{equation}

Finally, the vanishing boundary trace of \(\theta_{\lowH}\) ensures that \(\theta_{\lowH}\widetilde P_{\lowH}w_{\lowH}\in H_0^1(\Omega)\). Recalling
\[
  P_h w_{\lowH}
  =
  \Pi_h^{\mathrm{SZ}}
  (\theta_{\lowH}\widetilde P_{\lowH} w_{\lowH}),
\]
the Scott--Zhang stability \eqref{eq:pc-conf-sz-stability}, the preceding estimate \eqref{eq:pc-transfer-bound}, and coarse coercivity imply
\[
\begin{aligned}
  a_h(P_hw_{\lowH},P_hw_{\lowH})
  &\lesssim
  \|\nabla(\theta_{\lowH}\widetilde P_{\lowH}w_{\lowH})\|_{L^2(\Omega)}^2
  \\
  &\lesssim
  \|w_{\lowH}\|_{\mathrm{DG},H}^2
  \lesssim
  a_{\lowH}^{\mathrm{ag}}(w_{\lowH},w_{\lowH}).
\end{aligned}
\]
This proves \eqref{eq:pc-transfer-stability}.

\end{proof}

\subsection{Aggregate projection and stable decomposition}

We define an aggregate quasi-interpolation operator of Scott--Zhang type
\[
  Q_{\lowH}:V_h^{\mathrm{cf}}\longrightarrow V_{\lowH}^{\mathrm{ag}}
\]
by assigning the shared degrees of freedom once globally. For each vertex $\boldsymbol a$ of $\mathcal T_{\lowH}$, including boundary vertices, choose one incident aggregate $A_a$ as the sampling aggregate and let $\eta_a\in \mathbb P_k(A_a)$ satisfy
\[
  \int_{A_a}\eta_a p_k\,d\boldsymbol x=p_k(\boldsymbol a)
  \qquad\forall p_k\in \mathbb P_k(A_a).
\]
For $v_h\in V_h^{\mathrm{cf}}$, prescribe
\begin{equation}
  \label{eq:aggregate-scott-zhang}
  \begin{aligned}
    \DoF_a(Q_{\lowH}v_h)
    &=\int_{A_a}\eta_a v_h\,d\boldsymbol x, && \\
    \DoF_{\widetilde e,j}(Q_{\lowH}v_h)
    &=\DoF_{\widetilde e,j}(v_h), &&  j=1,\ldots,k-1, \\
    \DoF_{A,j}(Q_{\lowH}v_h)
    &=\DoF_{A,j}(v_h),
                                            && j = 1,\ldots,N_c.
  \end{aligned}
\end{equation}
The edge and cell functionals on the right hand side are defined by the integral formulas \eqref{eq:agg-pk-edge-dof} and \eqref{eq:agg-pk-cell-dof}, with the same index ranges. The shared degrees of freedom are single valued, and local unisolvence uniquely determines $Q_{\lowH}v_h\in V_{\lowH}^{\mathrm{ag}}$.

Define $\omegaA\subset\Omega$ as the union of $A$ and the aggregates sharing a vertex or edge with $A$.

\begin{lemmaa}\label{lem:pc-qh-stability}
Under the assumptions of Lemma \ref{lem:pc-transfer-stability}, the operator $Q_{\lowH}$ defined by \eqref{eq:aggregate-scott-zhang} satisfies
\begin{align}
    \|Q_{\lowH}v_h\|_{\mathrm{DG},H}
    &\le C_Q\|v_h\|_{A_h},
      \label{eq:pc-qh-dg-stability}\\
    \|v_h-Q_{\lowH}v_h\|_{L^2(A)}
    +H_A\|\nabla_{h}v_h-\nabla_{\lowH} Q_{\lowH}v_h\|_{L^2(A)}
    &\le C_QH_A\|\nabla_{h} v_h\|_{L^2(\omegaA)},
      \label{eq:pc-qh-local-approx}
\end{align}
for every $v_h\in V_h^{\mathrm{cf}}$ and $A\in\mathcal A_{\lowH}^{\mathrm{ag}}$. The constant $C_Q$ is independent of $h$, $H$, and $H/h$.
\end{lemmaa}

\begin{proof}
We first establish local stability and approximation, and then control the DG jumps using virtual edge trace estimates.

\emph{Local stability and approximation.} For each \(A\in\mathcal A_{\lowH}^{\mathrm{ag}}\), let \(c_A\) be the average of \(v_h\) over \(\omegaA\). The patch Poincar\'e inequality gives
\begin{equation}
  \|v_h-c_A\|_{L^2(\omegaA)}
  \le CH_A\|\nabla_{h} v_h\|_{L^2(\omegaA)}.
  \label{eq:pc-qh-patch-poincare}
\end{equation}

We extend the notation \(\mathcal D_A\) to functions on \(\omegaA\) using the sampling formulas in \eqref{eq:aggregate-scott-zhang}. For local polynomials in $\mathbb P_k(A)$ continued to the sampling aggregates, these formulas agree with the original degrees of freedom. The definition of \(Q_{\lowH}\) and constant reproduction therefore give
\[
  \mathcal D_A\bigl((Q_{\lowH}v_h)|_A-c_A\bigr)
  =
  \mathcal D_A(v_h-c_A).
\]
Testing the defining identity for \(\eta_a\) with \(\eta_a\), and using the polynomial point value bound and quasi-uniformity, gives \(\|\eta_a\|_{L^2(A_a)}\lesssim H_A^{-1}\). Thus, Cauchy--Schwarz and the normalization of the moments yield
\[
\begin{aligned}
  \left|\int_{A_a}\eta_a(v_h-c_A)\,d\boldsymbol x\right|
  &\lesssim H_A^{-1}\|v_h-c_A\|_{L^2(A_a)},\\
  |\DoF_{\widetilde e,j}(v_h-c_A)|
  &\lesssim H_A^{-1/2}\|v_h-c_A\|_{L^2(\widetilde e)},\\
  |\DoF_{A,j}(v_h-c_A)|
  &\lesssim H_A^{-1}\|v_h-c_A\|_{L^2(A)}.
\end{aligned}
\]
Therefore, combining the polynomial inverse estimate and stable unisolvence, we obtain
\begin{equation}
\begin{aligned}
  H_A^{-1}\|Q_{\lowH}v_h-c_A\|_{L^2(A)}
  +\|\nabla Q_{\lowH}v_h\|_{L^2(A)}
  &\lesssim H_A^{-1}\|Q_{\lowH}v_h-c_A\|_{L^2(A)}\\
  &\lesssim
  \left\|
    \mathcal D_A\bigl((Q_{\lowH}v_h)|_A-c_A\bigr)
  \right\|_{\ell^2}\\
  &=
  \|\mathcal D_A(v_h-c_A)\|_{\ell^2}\\
  &\lesssim
  H_A^{-1}\|v_h-c_A\|_{L^2(\omegaA)} 
    +\|\nabla_{h} v_h\|_{L^2(\omegaA)}\\
  &\lesssim
  \|\nabla_{h} v_h\|_{L^2(\omegaA)}.
\end{aligned}
\label{eq:pc-qh-local-stability}
\end{equation}
The local approximation estimate \eqref{eq:pc-qh-local-approx} now follows by the triangle inequality, subtracting the same constant \(c_A\) from \(v_h\) and \(Q_{\lowH}v_h\).

\emph{DG stability.} Since \(v_h\) is conforming and has zero Dirichlet trace, \(\jump{v_h}=0\) on both interior and Dirichlet boundary virtual edges. Hence,
\begin{equation}
  \jump{Q_{\lowH}v_h}
  =
  \jump{Q_{\lowH}v_h-v_h}.
  \label{eq:pc-qh-jump-identity}
\end{equation}
It therefore suffices to estimate the traces of the local approximation error. For \(\widetilde e\in\mathcal E(A)\), by Theorem \ref{thm:agg-trace-estimate} we have
\begin{equation}
\begin{aligned}
  H_A^{-1}
  \left\|(Q_{\lowH}v_h-v_h)|_A\right\|_{L^2(\widetilde e)}^2
  &\lesssim
  H_A^{-1}
  \left\|(Q_{\lowH}v_h)|_A-c_A\right\|_{L^2(\widetilde e)}^2
  +H_A^{-1}\|v_h-c_A\|_{L^2(\widetilde e)}^2\\
  &\lesssim
  H_A^{-2}\|Q_{\lowH}v_h-c_A\|_{L^2(A)}^2
  +H_A^{-2}\|v_h-c_A\|_{L^2(\omegaA)}^2
  +\|\nabla_{h} v_h\|_{L^2(\omegaA)}^2\\
  &\lesssim
  \|\nabla_{h} v_h\|_{L^2(\omegaA)}^2.
\end{aligned}
\label{eq:pc-qh-trace-error}
\end{equation}

Combining \eqref{eq:pc-qh-jump-identity} with \eqref{eq:pc-qh-trace-error} yields
\begin{equation}
\begin{aligned}
  H^{-1}\|\jump{Q_{\lowH}v_h}\|_{L^2(\widetilde e)}^2
  \lesssim
  \|\nabla_{h} v_h\|_{L^2(\omegaA)}^2.
\end{aligned}
\label{eq:pc-qh-jump-bound}
\end{equation}
Finally summing the local gradient bound \eqref{eq:pc-qh-local-stability} and the jump bound \eqref{eq:pc-qh-jump-bound}, and using bounded patch overlap, we conclude that
\[
  \|Q_{\lowH}v_h\|_{\mathrm{DG},H}^2
  \lesssim
  \|\nabla_{h} v_h\|_{L^2(\Omega)}^2
  \lesssim
  \|v_h\|_{A_h}^2.
\]
This proves \eqref{eq:pc-qh-dg-stability}.

\end{proof}

\begin{lemmaa}\label{lem:pc-stable-decomposition}
Under the assumptions of Lemma \ref{lem:pc-transfer-stability},
for every \(v_h\in V_h^{\mathrm{cf}}\), the quasi-interpolant \(Q_{\lowH}v_h\) and its repaired fine grid representation \(P_hQ_{\lowH}v_h\) satisfy
\begin{align}
  a_{\lowH}^{\mathrm{ag}}(Q_{\lowH}v_h,Q_{\lowH}v_h)
  &\le C\|v_h\|_{A_h}^2,
  \label{eq:pc-coarse-part-stable}\\
  \|P_hQ_{\lowH}v_h\|_{A_h}
  &\le C\|v_h\|_{A_h},
  \label{eq:pc-projected-energy-stable}\\
  \|v_h-P_hQ_{\lowH}v_h\|_{L^2(\Omega)}
  &\le C H\|v_h\|_{A_h}.
  \label{eq:pc-fine-remainder-l2}
\end{align}
\end{lemmaa}

\begin{proof}
Set $q_{\lowH}:=Q_{\lowH}v_h$. By \eqref{eq:agg-continuity} and \eqref{eq:pc-qh-dg-stability},
\begin{equation}
  a_{\lowH}^{\mathrm{ag}}(q_{\lowH},q_{\lowH})
  \le C\|q_{\lowH}\|_{\mathrm{DG},H}^2
  \le C\|v_h\|_{A_h}^2.
  \notag
\end{equation}
Togather with \eqref{eq:pc-transfer-stability} then gives
\begin{equation}
  \|P_hq_{\lowH}\|_{A_h}^2
  \le C_P a_{\lowH}^{\mathrm{ag}}(q_{\lowH},q_{\lowH})
  \le C\|v_h\|_{A_h}^2.
  \notag
\end{equation}
These prove \eqref{eq:pc-coarse-part-stable} and \eqref{eq:pc-projected-energy-stable}.

It remains to prove \eqref{eq:pc-fine-remainder-l2}. Write $q_A:=q_{\lowH}|_A$ and set
\[
  z:=\widetilde P_{\lowH}q_{\lowH}
    =\sum_A\phi_AE_Aq_A.
\]
For each aggregate $A$, let $c_A$ be the average of $v_h$ over $\omegaA$. Since $E_A$ preserves constants and $\omegaAPU\subset\omegaA$, polynomial extension stability, \eqref{eq:pc-qh-local-approx}, and the patch Poincar\'e inequality yield
\begin{equation}
\begin{aligned}
  \|v_h-E_Aq_A\|_{L^2(\omegaAPU)}
  &\le
  \|v_h-c_A\|_{L^2(\omegaAPU)}
  +C_E\|q_A-c_A\|_{L^2(A)}
  \\
  &\le
  C\|v_h-c_A\|_{L^2(\omegaA)}
  +C_E\|q_A-v_h\|_{L^2(A)}
  \\
  &\le
  CH_A\|\nabla_hv_h\|_{L^2(\omegaA)}.
\end{aligned}
\notag
\end{equation}
Using $\sum_A\phi_A=1$, the support and boundedness of $\phi_A$, and bounded patch overlap, we obtain
\begin{equation}
\begin{aligned}
  \|v_h-z\|_{L^2(\Omega)}^2
  &=
  \left\|
    \sum_A\phi_A(v_h-E_Aq_A)
  \right\|_{L^2(\Omega)}^2
  \\
  &\le
  C\sum_A
  \|v_h-E_Aq_A\|_{L^2(\omegaAPU)}^2
  \\
  &\le
  CH^2\sum_A
  \|\nabla_hv_h\|_{L^2(\omegaA)}^2
  \le CH^2\|v_h\|_{A_h}^2.
\end{aligned}
\label{eq:pc-decomp-blended-approx}
\end{equation}

The boundary layer estimate \eqref{eq:pc-transfer-boundary-layer} gives
\[
  \|z\|_{L^2(\Omega_{\partial,H})}
  \le CH\|q_{\lowH}\|_{\mathrm{DG},H}.
\]
Since $1-\theta_{\lowH}$ is supported in $\Omega_{\partial,H}$ and $0\le\theta_{\lowH}\le1$, we obtain
\begin{equation}
\begin{aligned}
  \|v_h-\theta_{\lowH} z\|_{L^2(\Omega)}
  &\le
  \|v_h-z\|_{L^2(\Omega)}
  +\|(1-\theta_{\lowH})z\|_{L^2(\Omega)}
  \\
  &\le
  \|v_h-z\|_{L^2(\Omega)}
  +CH\|q_{\lowH}\|_{\mathrm{DG},H}
  \\
  &\le CH\|v_h\|_{A_h}.
\end{aligned}
\label{eq:pc-decomp-cutoff-approx}
\end{equation}

By \eqref{eq:pc-transfer-bound} we have
\[
  \|\nabla \theta_{\lowH} z\|_{L^2(\Omega)}
  =
  \left\|
    \nabla\bigl(
      \theta_{\lowH}\widetilde P_{\lowH}q_{\lowH}
    \bigr)
  \right\|_{L^2(\Omega)}
  \le
  C\|q_{\lowH}\|_{\mathrm{DG},H}
  \le
  C\|v_h\|_{A_h}.
\]
Finally, since $P_hq_{\lowH}=\Pi_h^{\mathrm{SZ}}\theta_{\lowH} z$, the Scott--Zhang approximation estimate and $h\lesssim H$ yield
\begin{equation}
\begin{aligned}
  \|v_h-P_hq_{\lowH}\|_{L^2(\Omega)}
  &\le
  \|v_h-\theta_{\lowH} z\|_{L^2(\Omega)}
  +\|\theta_{\lowH} z-\Pi_h^{\mathrm{SZ}}\theta_{\lowH} z\|_{L^2(\Omega)}
  \\
  &\le
  CH\|v_h\|_{A_h}
  +Ch\|\nabla \theta_{\lowH} z\|_{L^2(\Omega)}
  \\
  &\le
  CH\|v_h\|_{A_h}.
\end{aligned}
\label{eq:pc-decomp-remainder-bound}
\end{equation}
This proves \eqref{eq:pc-fine-remainder-l2}.
\end{proof}

\subsection{Convergence analysis}

The preceding lemmas establish the stability and approximation properties required for the two level analysis. We now combine these estimates with overlapping Schwarz and auxiliary space theory. Define the two level preconditioner $B_h$ by
\begin{equation}
  I-B_hA_h
  =
  (I-S_h^TA_h)
  \left(
    I-P_h(A_{\lowH}^{\ag})^{-1}P_h^TA_h
  \right)
  (I-S_hA_h).
  \label{eq:pc-multiplicative}
\end{equation}

\begin{theorem}\label{thm:pc-overlapping-block}
Under the geometric conditions \textup{(G1)}--\textup{(G4)} and the smallness conditions \eqref{eq:fan-delta-small}, \eqref{eq:fan-edge-short}, \eqref{eq:deviation_solvability} and \eqref{eq:pc-geometric-smallness}, the preconditioner $B_h$ defined by \eqref{eq:pc-multiplicative} is symmetric positive definite, and its spectral condition number satisfies
\begin{equation}
  \operatorname{cond}(B_hA_h)\le C.
  \label{eq:pc-block-condition-number}
\end{equation}
The constant $C$ is independent of $h$, $H$, and $H/h$.
\end{theorem}

\begin{proof}
For the analysis, introduce the associated additive Schwarz operator
\begin{equation}
  R_{\mathrm{ov}}
  :=
  \sum_{A\in\mathcal A_{\lowH}^{\mathrm{ag}}}
  R_A^T A_{h,A}^{-1}R_A.
  \label{eq:pc-block-smoother}
\end{equation}
The patches $\{\omega_A^{\mathrm{ov}}\}$ have uniformly bounded overlap, and the associated partition of unity $\{\phi_A\}$ satisfies $\|\nabla\phi_A\|_{L^\infty(\Omega)}\le CH^{-1}$, with $C$ independent of the grid sizes. The standard Schwarz localization estimate \cite[Chapters~2--3]{ToselliWidlund2005} therefore gives
\begin{equation}
  \|z_h\|_{A_h}^{2}
  \lesssim
  \|z_h\|_{R_{\mathrm{ov}}^{-1}}^{2}
  \lesssim
  \|z_h\|_{A_h}^{2}
  +
  H^{-2}\|z_h\|_{L^2(\Omega)}^{2},
  \qquad z_h\in V_h^{\mathrm{cf}}.
  \label{eq:pc-block-schwarz-estimate}
\end{equation}

Set
\begin{equation}
  \overline S_h
  :=
  S_h+S_h^T-S_h^TA_hS_h,
  \qquad
  \widehat P_h
  :=
  (I-S_h^TA_h)P_h.
  \label{eq:pc-symmetrized-smoother}
\end{equation}
Since the local matrices are exact Galerkin restrictions, each $B_iA_h$ is the $A_h$-orthogonal projection onto $V_{h,A_i}$. Both the forward and backward error propagation operators are therefore contractions in the $A_h$-norm. Moreover, the local spaces $V_{h,A}$, $A\in\mathcal A_{\lowH}^{\ag}$  span $V_h^{\mathrm{cf}}$, so
\begin{equation}
  0\prec\overline S_h\preceq A_h^{-1}.
  \label{eq:pc-symmetrized-smoother-bound}
\end{equation}
The uniformly bounded local patch interactions also give the standard additive--multiplicative Schwarz comparison
\begin{equation}
  R_{\mathrm{ov}}
  \preceq
  C_{\mathrm{int}}\overline S_h,
  \label{eq:pc-schwarz-comparison}
\end{equation}
where $C_{\mathrm{int}}$ depends only on the uniform local interaction bound.

We next establish a stability estimate for the backward Schwarz correction. For any $u_h\in V_h^{\mathrm{cf}}$, let $d_i\in V_{h,A_i}$ denote the local corrections generated by the backward sweep applied to the residual $A_hu_h$. Then
\[
  S_h^TA_hu_h=\sum_{i=1}^N d_i.
\]
Orthogonality of the exact local corrections gives
\[
  \sum_{i=1}^N\|d_i\|_{A_h}^2
  =
  \|u_h\|_{A_h}^2
  -
  \|(I-S_h^TA_h)u_h\|_{A_h}^2
  \le
  \|u_h\|_{A_h}^2.
\]
Using the additive Schwarz variational characterization \cite[Theorem~4.4]{xu2017algebraic} and \eqref{eq:pc-schwarz-comparison}, we obtain
\begin{equation}
\begin{aligned}
  \|S_h^TA_hu_h\|_{\overline S_h^{-1}}^2
  &\lesssim
  \|S_h^TA_hu_h\|_{R_{\mathrm{ov}}^{-1}}^2\\
  &\le
  \sum_{i=1}^N\|d_i\|_{A_h}^2
  \le
  \|u_h\|_{A_h}^2.
\end{aligned}
  \label{eq:pc-backward-sweep-stability}
\end{equation}

Expanding \eqref{eq:pc-multiplicative} yields
\begin{equation}
  B_h
  =
  \overline S_h
  +
  \widehat P_h
  (A_{\lowH}^{\ag})^{-1}
  \widehat P_h^T.
  \label{eq:pc-multiplicative-expansion}
\end{equation}
In particular, $B_h$ is symmetric positive definite.

We apply the fictitious space lemma to $V_h^{\mathrm{cf}}\times V_{\lowH}^{\mathrm{ag}}$, equipped with the energy
\[
  \|z_h\|_{\overline S_h^{-1}}^2
  +
  a_{\lowH}^{\mathrm{ag}}(w_{\lowH},w_{\lowH}),
\]
and the surjective map
\[
  (z_h,w_{\lowH})
  \longmapsto
  z_h+\widehat P_hw_{\lowH}.
\]
We verify its continuity and stable decomposition properties.

First, \eqref{eq:pc-symmetrized-smoother-bound}, the contraction property of the backward sweep, and \eqref{eq:pc-transfer-stability} imply
\[
  \|z_h\|_{A_h}
  \le
  \|z_h\|_{\overline S_h^{-1}},
  \qquad
  \|\widehat P_hw_{\lowH}\|_{A_h}
  \le
  \|P_hw_{\lowH}\|_{A_h}
  \lesssim
  a_{\lowH}^{\mathrm{ag}}
    (w_{\lowH},w_{\lowH})^{1/2}.
\]
Consequently,
\begin{equation}
  \|z_h+\widehat P_hw_{\lowH}\|_{A_h}^2
  \lesssim
  \|z_h\|_{\overline S_h^{-1}}^2
  +
  a_{\lowH}^{\mathrm{ag}}(w_{\lowH},w_{\lowH}).
  \label{eq:pc-product-space-continuity}
\end{equation}

For the stable decomposition, let $v_h\in V_h^{\mathrm{cf}}$ and set
\[
  w_{\lowH}:=Q_{\lowH}v_h,
  \qquad
  r_h:=v_h-P_hw_{\lowH}.
\]
By \eqref{eq:pc-block-schwarz-estimate} and \eqref{eq:pc-coarse-part-stable},
\[
\begin{aligned}
  a_{\lowH}^{\mathrm{ag}}(w_{\lowH},w_{\lowH})
  +
  \|r_h\|_{R_{\mathrm{ov}}^{-1}}^2
  &\lesssim
  a_{\lowH}^{\mathrm{ag}}(w_{\lowH},w_{\lowH})
  +
  \|r_h\|_{A_h}^2
  +
  H^{-2}\|r_h\|_{L^2(\Omega)}^2\\
  &\lesssim
  \|v_h\|_{A_h}^2.
\end{aligned}
\]
Define
\[
  z_h
  :=
  v_h-\widehat P_hw_{\lowH}
  =
  r_h+S_h^TA_hP_hw_{\lowH}.
\]
Then $v_h=z_h+\widehat P_hw_{\lowH}$. Using \eqref{eq:pc-schwarz-comparison}, \eqref{eq:pc-backward-sweep-stability}, and \eqref{eq:pc-transfer-stability}, we obtain
\begin{equation}
\begin{aligned}
  \|z_h\|_{\overline S_h^{-1}}^2
  +
  a_{\lowH}^{\mathrm{ag}}(w_{\lowH},w_{\lowH})
  &\lesssim
  \|r_h\|_{R_{\mathrm{ov}}^{-1}}^2
  +
  \|P_hw_{\lowH}\|_{A_h}^2
  +
  a_{\lowH}^{\mathrm{ag}}(w_{\lowH},w_{\lowH})\\
  &\lesssim
  \|v_h\|_{A_h}^2.
\end{aligned}
  \label{eq:pc-block-stable-splitting}
\end{equation}

The continuity estimate \eqref{eq:pc-product-space-continuity} and the stable decomposition \eqref{eq:pc-block-stable-splitting} verify the hypotheses of the fictitious space lemma \cite[Theorem~6.3]{xu2017algebraic}. Together with \eqref{eq:pc-multiplicative-expansion}, they yield \eqref{eq:pc-block-condition-number}. The argument requires no Galerkin relation between $A_{\lowH}^{\ag}$ and $P_h^TA_hP_h$.
\end{proof}

\section{Numerical experiments}
\label{sec:aggpoisson-experiments}

The experiments in this section examine the approximation and preconditioning properties analyzed in Section~2 and Section~3.  For polynomial degrees $k=1,2,3$, we examine the convergence of the aggregate discretization in the DG norm under grid refinement, and compare the performance of the two level aggregate preconditioner (AggPC) with that of the one level overlapping symmetric multiplicative Schwarz (SMS) preconditioner.  Both tests solve $-\nabla\cdot(\kappa\nabla u)=f$ with diffusion coefficient $\kappa=1$ and Dirichlet data $g_D=u|_{\partial\Omega}$ on the boundary of the computational domain $\Omega$. For degree $k$, the interior penalty weight is chosen as $\eta/H$ with $\eta=10k^2$. In the convergence tables, $e_{\lowH}:=u-u_{\lowH}$ denotes the discretization error, where $u$ is the exact solution and $u_{\lowH}$ is the aggregated finite element solution of \eqref{eq:agg-method}.

In the implementation of the preconditioner, the overlapping patches used by the smoother are constructed by adding successive layers of fine grid triangles. As the fine grid is refined, the number of layers is increased to keep the overlap width proportional to the aggregate size $H$. The FGMRES runs with SMS and AggPC use a stopping tolerance of $10^{-8}$ for the relative residual $\|b_h-A_h x\|_2/\|b_h\|_2$.

\subsection{Square domain}
\label{subsec:aggpoisson-square}

\begin{figure}[htbp]
  \centering
  \begin{subfigure}[t]{0.42\linewidth}
    \centering
    \includegraphics[width=\linewidth]{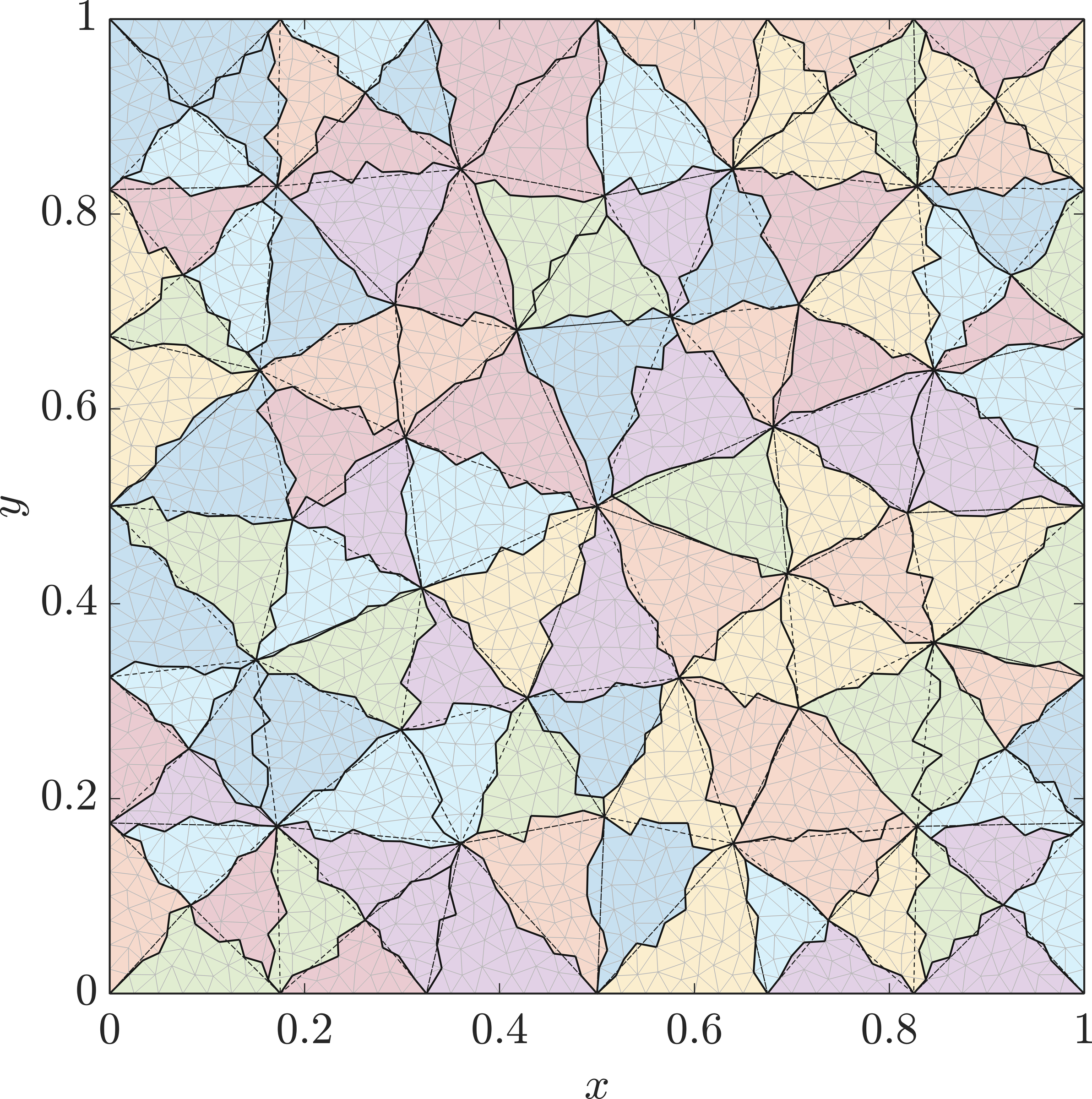}
\caption{Aggregated grid.}
    \label{fig:aggpoisson-square-aggregates}
  \end{subfigure}\hfill
  \begin{subfigure}[t]{0.5\linewidth}
    \centering
    \includegraphics[width=\linewidth]{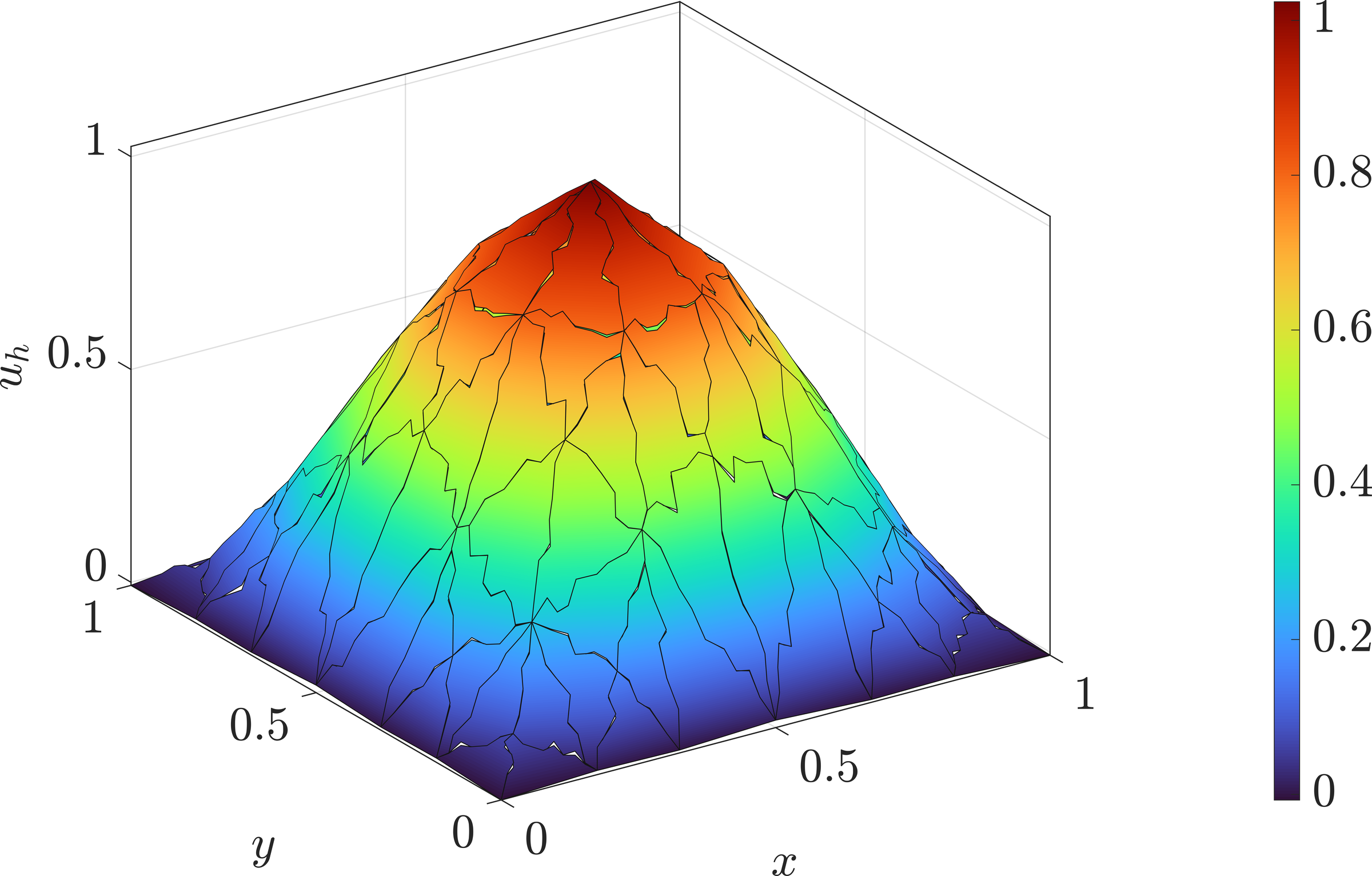}
\caption{Aggregated $P_1$ DG solution.}
    \label{fig:aggpoisson-square-solution}
  \end{subfigure}
\caption{Square domain: aggregate grid and discontinuous aggregated solution. \label{fig:aggpoisson-square}}
\end{figure}

We first consider the unit square $\Omega=(0,1)^2$ for the refinement study. The exact solution and the corresponding forcing term are
\[
  u(x,y)=\sin(\pi x)\sin(\pi y), \qquad f(x,y)=2\pi^2 u(x,y),
\]
with homogeneous Dirichlet boundary conditions.  Four levels of successively refined grids are used, with an average of approximately 40--41 fine grid triangles per aggregate on each level, as shown in Table~\ref{tab:aggpoisson-square-grid}. The level 2 grid and its aggregated $P_1$ solution are shown together in Figure~\ref{fig:aggpoisson-square}. The solution is evaluated independently on each aggregate so that the trace jump remains visible.

The DG error reported in Table~\ref{tab:aggpoisson-square-convergence} show the expected asymptotic convergence rates for all three polynomial degrees, consistent with the theoretical predictions for the aggregated discretization. Table~\ref{tab:aggpoisson-square-iterations} shows that the iteration counts for the two level AggPC are much less sensitive to grid refinement than those for the one level SMS, which increase as the fine grid is refined.

\begin{table}[htbp]
\centering
\caption{Square grid sizes used in the refinement study.}
\label{tab:aggpoisson-square-grid}
\begin{tabular}{r r r r}
\toprule
Level & Aggregate & Fine grid & Average fine elements\\
      & elements   & elements  & per aggregate\\
\midrule
1 & 26    & 1,026   & 39.5\\
2 & 104   & 4,240   & 40.8\\
3 & 416   & 16,970  & 40.8\\
4 & 1,690 & 67,574  & 40.0\\
\bottomrule
\end{tabular}
\end{table}

\begin{table}[htbp]
\centering
\caption{Aggregated DG convergence on the square domain.}
\label{tab:aggpoisson-square-convergence}
\begin{tabular}{rrrrrrr}
\toprule
$\ell$ & \multicolumn{2}{c}{$P_1$} & \multicolumn{2}{c}{$P_2$} & \multicolumn{2}{c}{$P_3$}\\
\cmidrule(lr){2-3}\cmidrule(lr){4-5}\cmidrule(lr){6-7}
& $\|e_{\lowH}\|_{\mathrm{DG}, H}$ & rate & $\|e_{\lowH}\|_{\mathrm{DG}, H}$ & rate & $\|e_{\lowH}\|_{\mathrm{DG}, H}$ & rate\\
\midrule
1 & $8.173 \times 10^{-1}$ & -- & $1.239 \times 10^{-1}$ & -- & $1.462 \times 10^{-2}$ & -- \\
2 & $4.018 \times 10^{-1}$ & 1.02 & $3.846 \times 10^{-2}$ & 1.69 & $2.153 \times 10^{-3}$ & 2.76 \\
3 & $2.083 \times 10^{-1}$ & 0.95 & $9.740 \times 10^{-3}$ & 1.98 & $2.790 \times 10^{-4}$ & 2.95 \\
4 & $1.064 \times 10^{-1}$ & 0.97 & $2.158 \times 10^{-3}$ & 2.17 & $3.404 \times 10^{-5}$ & 3.03 \\
\bottomrule
\end{tabular}
\end{table}

\begin{table}[htbp]
\centering
\caption{Preconditioned FGMRES iterations on the square domain.}
\label{tab:aggpoisson-square-iterations}
\begin{tabular}{rrrrrrr}
\toprule
$\ell$ & \multicolumn{2}{c}{$P_1$} & \multicolumn{2}{c}{$P_2$} & \multicolumn{2}{c}{$P_3$}\\
\cmidrule(lr){2-3}\cmidrule(lr){4-5}\cmidrule(lr){6-7}
& SMS & AggPC & SMS & AggPC & SMS & AggPC\\
\midrule
1 & 8 & 6 & 10 & 6 & 11 & 5 \\
2 & 14 & 7 & 19 & 6 & 20 & 6 \\
3 & 24 & 7 & 35 & 6 & 37 & 6 \\
4 & 51 & 7 & 73 & 6 & 81 & 6 \\
\bottomrule
\end{tabular}
\end{table}

\subsection{Peanut domain}
\label{subsec:aggpoisson-peanut}

For the peanut shaped domain, the exact solution and the corresponding forcing term are given by
\[
  \begin{array}{@{}r@{}l@{}}
    u(x,y) & {}= \cos(4\pi x)\sin(3\pi y)+\frac{1}{4}e^{x+y}, \\
    f(x,y) & {}= 25\pi^2\cos(4\pi x)\sin(3\pi y)-\frac{1}{2}e^{x+y}.
  \end{array}
\]
The Dirichlet data $g_D$ are prescribed by evaluating $u$ on the polygonal boundary of each fine grid.

The smooth boundary of the peanut shaped domain is approximated by straight boundary edges of the fine grid. The aggregate grid is constructed directly by grouping fine grid elements, thereby preserving the polygonal boundary representation. This reflects a common practical situation in which the domain geometry is available solely through an existing fine grid. Four levels of successively refined grids are used, with an average of approximately 64--69 fine grid triangles per aggregate on each level, as shown in Table~\ref{tab:aggpoisson-peanut-grid}.

\begin{figure}[htbp]
  \centering
  \begin{subfigure}[t]{0.5\linewidth}
    \centering
    \includegraphics[width=\linewidth]{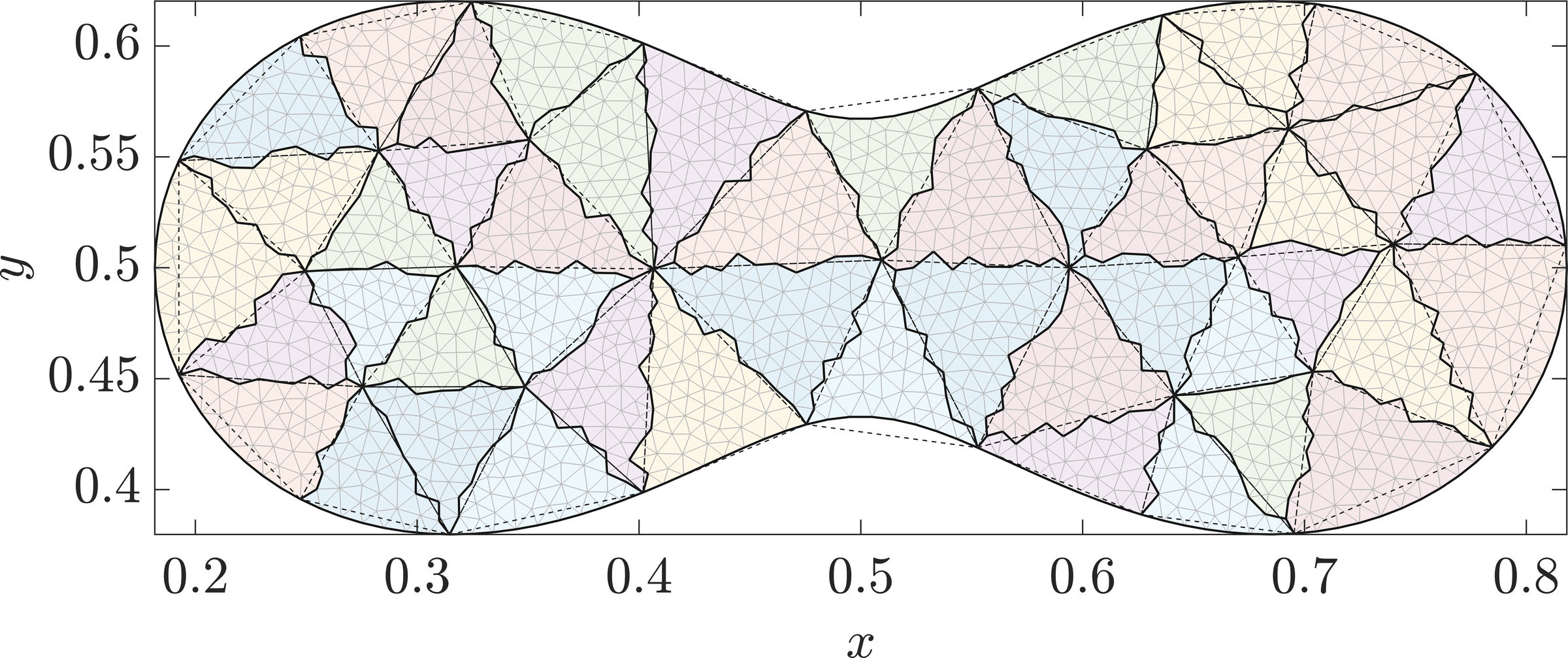}
\caption{Aggregated elements.}
    \label{fig:aggpoisson-peanut-aggregates}
  \end{subfigure}\hfill
  \begin{subfigure}[t]{0.42\linewidth}
    \centering
    \includegraphics[width=\linewidth]{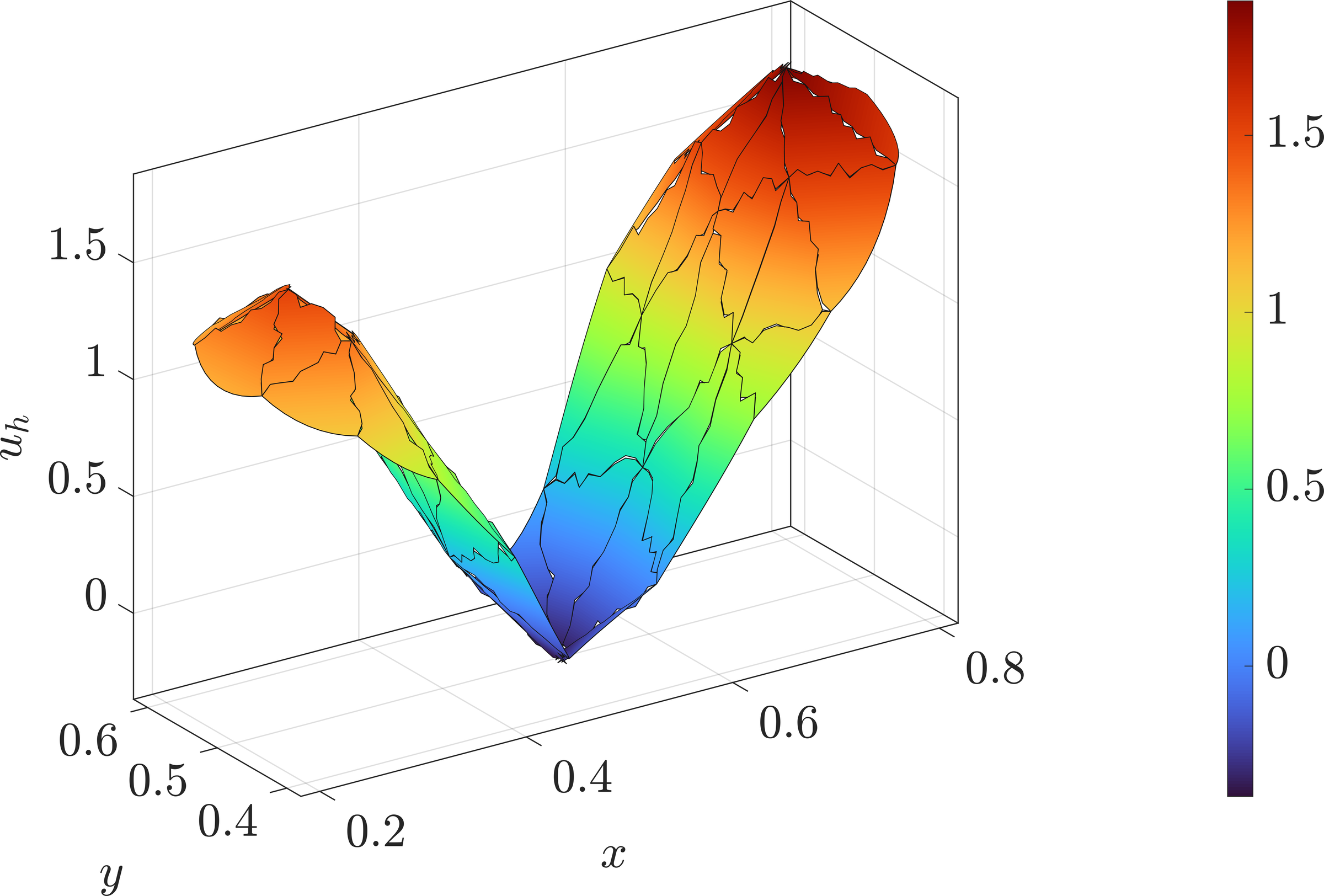}
\caption{Aggregated $P_1$ DG solution.}
    \label{fig:aggpoisson-peanut-solution}
  \end{subfigure}
\caption{Peanut domain: aggregate grid and discontinuous aggregated solution. \label{fig:aggpoisson-peanut}}
\end{figure}

The DG error reported in Table~\ref{tab:aggpoisson-peanut-convergence} again exhibits the expected convergence behavior under refinement, with aggregation performed on the supplied polygonal fine grid approximating the curved domain. Table~\ref{tab:aggpoisson-peanut-iterations} shows that the iteration counts for the two level AggPC remain comparatively stable under grid refinement, whereas those for the one level SMS are more sensitive to the increasing resolution. These observations support the discretization and preconditioning results established in Sections~2 and~3, respectively.

\begin{table}[htbp]
\centering
\caption{Peanut grid sizes used in the refinement study.}
\label{tab:aggpoisson-peanut-grid}
\begin{tabular}{r r r r}
\toprule
Level & Aggregate & Fine grid & Average fine elements\\
      & elements   & elements  & per aggregate\\
\midrule
1 & 47    & 3,234   & 68.8\\
2 & 200   & 13,024  & 65.1\\
3 & 809   & 51,769  & 64.0\\
4 & 3,234 & 205,997 & 63.7\\
\bottomrule
\end{tabular}
\end{table}

\begin{table}[htbp]
\centering
\caption{Aggregated DG convergence on the peanut domain.}
\label{tab:aggpoisson-peanut-convergence}
\begin{tabular}{rrrrrrr}
\toprule
$\ell$ & \multicolumn{2}{c}{$P_1$} & \multicolumn{2}{c}{$P_2$} & \multicolumn{2}{c}{$P_3$}\\
\cmidrule(lr){2-3}\cmidrule(lr){4-5}\cmidrule(lr){6-7}
& $\|e_{\lowH}\|_{\mathrm{DG}, H}$ & rate & $\|e_{\lowH}\|_{\mathrm{DG}, H}$ & rate & $\|e_{\lowH}\|_{\mathrm{DG}, H}$ & rate\\
\midrule
1 & $1.025 \times 10^{0}$ & -- & $1.629 \times 10^{-1}$ & -- & $1.804 \times 10^{-2}$ & -- \\
2 & $4.688 \times 10^{-1}$ & 1.13 & $3.609 \times 10^{-2}$ & 2.17 & $1.968 \times 10^{-3}$ & 3.20 \\
3 & $2.235 \times 10^{-1}$ & 1.07 & $8.410 \times 10^{-3}$ & 2.10 & $2.241 \times 10^{-4}$ & 3.13 \\
4 & $1.111 \times 10^{-1}$ & 1.01 & $1.984 \times 10^{-3}$ & 2.08 & $2.475 \times 10^{-5}$ & 3.18 \\
\bottomrule
\end{tabular}
\end{table}

\begin{table}[htbp]
\centering
\caption{Preconditioned FGMRES iterations on the peanut domain.}
\label{tab:aggpoisson-peanut-iterations}
\begin{tabular}{rrrrrrr}
\toprule
$\ell$ & \multicolumn{2}{c}{$P_1$} & \multicolumn{2}{c}{$P_2$} & \multicolumn{2}{c}{$P_3$}\\
\cmidrule(lr){2-3}\cmidrule(lr){4-5}\cmidrule(lr){6-7}
& SMS & AggPC & SMS & AggPC & SMS & AggPC\\
\midrule
1 & 11 & 7 & 14 & 6 & 14 & 5 \\
2 & 21 & 7 & 26 & 6 & 27 & 5 \\
3 & 38 & 7 & 49 & 6 & 50 & 5 \\
4 & 77 & 7 & 99 & 6 & 101 & 5 \\
\bottomrule
\end{tabular}
\end{table}

\section{Conclusion}

We have developed an aggregated finite element method for the Poisson problem that reduces the number of unknowns while preserving the geometry represented by an existing fine grid. Under the stated geometric admissibility conditions, we established uniform unisolvence and a priori error estimates. The aggregated space also provides a coarse space for two level preconditioning, with a spectral condition number bound independent of the fine grid size, the aggregate size, and their ratio.  Numerical experiments confirm the predicted convergence rates and show nearly constant iteration counts under refinement.  Future work will focus on extending the aggregated construction to the mixed Poisson problem and the Stokes equations.

\section*{Acknowledgements}

This work was supported by the Strategic Priority Research Program of the Chinese Academy of Sciences, Grant No. XDB0640000 and XDB0640300, the National Natural Science Foundation of China under Grant No. 12171464 and 62231016.

\appendix

\section{Auxiliary estimates for virtual edges}
\label{app:virtual-edge-estimates}

This appendix collects two auxiliary results used in the analysis. The first  establishes the nondegeneracy of the fan triangles needed for the trace estimate.  The second gives a Poincar\'e--Friedrichs inequality in a virtual edge strip, which is used to compare neighboring polynomial continuations.

\subsection{ The proof of Lemma~\ref{lem:fan}}
\begin{proof}
Fix $e$ and $j$. For the outer midpoint choice, first suppose that
$K^{\mathrm{out}}=\widehat K_A^{\mathrm{out}}$. Write
$K^{\mathrm{out}}=\operatorname{conv}\{A,B,C\}$ with $[A,B]$ the side
corresponding to $e$. We abbreviate
\[
  \begin{aligned}
    &F:=\boldsymbol q_{e,j}^{-},\quad
     G:=\boldsymbol q_{e,j}^{+},\quad
     M:=\boldsymbol p_{e}^{(1)},\quad
     N:=\boldsymbol p_{e}^{(2)},\\
    &H:=H_e,\quad
     L:=|A-B|,\quad
     \ell:=\ell_{e,j}=|F-G|.
  \end{aligned}
\]
Here $M$ and $N$ denote the midpoints of $AC$ and $BC$, respectively. Let $\alpha_A$, $\alpha_B$, and $\alpha_C$ be the interior angles of $K^{\mathrm{out}}$. Let us denote by $\operatorname{ang}(\ell_1,\ell_2)\in[0,\pi/2]$ the smaller angle between two unoriented lines. We use the notation that a line is represented by a pair of distinct points on it.

We first establish a uniform separation of the midpoint directions at points of $e$. Then we transfer this separation to $F$ and select a midpoint that gives the required base angle and distance bounds. The geometry is illustrated in Fig.~\ref{fig:fan_proof}.
\begin{figure}[hb]
  \centering
  \includegraphics[width=0.4\linewidth]{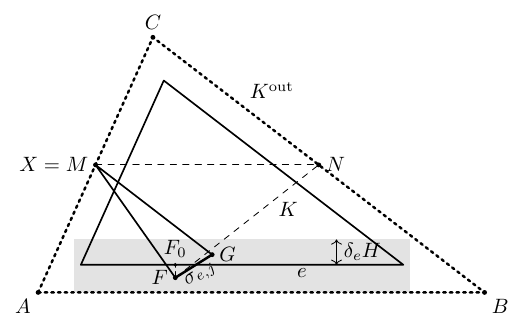}
\caption{Geometry used in the fan argument. The figure shows the case $X=M$; the case $X=N$ is analogous.}
  \label{fig:fan_proof}
\end{figure}

\emph{Separation on the reference edge.} By homothety, the altitude of $K^{\mathrm{out}}$ relative to $[A,B]$ is $\widehat H=(1+\rho/r_K)H\le 2H$. Choose coordinates
\[
  A=(0,0),\qquad B=(L,0),\qquad C=(u,\widehat H),
\]
so that
\[
  M=\left(\frac u2,\frac{\widehat H}2\right),\qquad
  N=\left(\frac{u+L}{2},\frac{\widehat H}2\right).
\]
The line of $e$ has height $\rho$. The midpoint height above that line is
\[
  H_{\mathrm{mid}}:=\frac{\widehat H}{2}-\rho
   =\frac H2+\rho\left(\frac{H}{2r_K}-1\right)
   \ge\frac H2\ge\frac{\widehat H}{4},
\]
since $r_K<H/2$. For $Q=(t,\rho)\in K^{\mathrm{out}}\cap\operatorname{aff}(e)$, set $\theta(t):=\angle MQN$. Then
\[
  \cot\theta(t)
  =
  \frac{
    \left(t-\frac u2-\frac L4\right)^2
    +H_{\mathrm{mid}}^2-\frac{L^2}{16}}
    {L H_{\mathrm{mid}}/2}.
\]
Hence $\cot\theta(t)$ is convex, so its maximum on the slice $K^{\mathrm{out}}\cap\operatorname{aff}(e)$ is attained at one of its endpoints. At the endpoint of the slice on $VC$, for $V=A,B$, the formula gives
\[
  \cot\theta(t)
  =\cot\alpha_V+\frac{2H_{\mathrm{mid}}}{L\sin^2\alpha_V}
  \le 2\cot\alpha_V+\cot\alpha_C,
\]
using $2H_{\mathrm{mid}}\le\widehat H$ and $\widehat H/(L\sin^2\alpha_V)=\cot\alpha_V+\cot\alpha_C$ by the sine rule.
Since $\alpha_A,\alpha_B,\alpha_C\ge\alpha_0$, it follows that
\[
  \theta(t)
  \ge
  \arctan\!\left(\frac{\tan\alpha_0}{3}\right)
  \ge \frac{\alpha_0}{3}.
\]
On the other hand, the same quadratic has its global minimum at $t=u/2+L/4$, which yields
\[
  \theta(t)
  \le
  2\arctan\!\left(\frac{L}{4H_{\mathrm{mid}}}\right).
\]
Since
\[
  \frac{L}{\widehat H}
  =\cot\alpha_A+\cot\alpha_B
  \le 2\cot\alpha_0,
\]
and $4H_{\mathrm{mid}}\ge\widehat H$, we obtain $\theta(t)\le 2\arctan(2\cot\alpha_0)\le\pi-\alpha_0$. In particular, on $e$,
\begin{equation}
  \label{eq:fan-proof-reference-separation-short}
  \operatorname{ang}(QM,QN)
  =\min\{\theta(t),\pi-\theta(t)\}
  \ge \frac{\alpha_0}{3},
  \qquad\forall Q\in e.
\end{equation}

\emph{Perturbation from the reference edge.} Let $F_0$ be the closest point to $F$ on the closed segment $e$. The definition of $\delta_e$ gives
\[
  |F-F_0|
  =\operatorname{dist}(F,e)
  \le\rho_{\widetilde e}
  \le\delta_eH.
\]
Since $F_0\in e$, we have $|F_0Y|\ge H_{\mathrm{mid}}\ge H/2$ for $Y\in\{M,N\}$. Hence
\[
  \sin\operatorname{ang}(FY,F_0Y)
  =
  \frac{
    \operatorname{dist}
      \bigl(F_0,\operatorname{aff}\{F,Y\}\bigr)}
    {|F_0Y|}
  \le
  \frac{|F-F_0|}{|F_0Y|}
  \le 2\delta_e.
\]
Therefore,
\begin{equation}
  \label{eq:fan-FY0F0}
  \operatorname{ang}(FY,F_0Y)
  \le\arcsin(2\delta_e),
  \qquad Y\in\{M,N\}.
\end{equation}
Combining \eqref{eq:fan-FY0F0} with \eqref{eq:fan-proof-reference-separation-short} and using the triangle inequality for line angles, we obtain
\[
  \begin{aligned}
    \frac{\alpha_0}{3}
    &\le \operatorname{ang}(F_0M,F_0N)\\
    &\le \operatorname{ang}(F_0M,FM)
       +\operatorname{ang}(FM,FN)
       +\operatorname{ang}(FN,F_0N)\\
    &\le \operatorname{ang}(FM,FN)
       +2\arcsin(2\delta_e).
  \end{aligned}
\]
Hence, by \eqref{eq:fan-delta-small},
\[
  \operatorname{ang}(FM,FN)
  \ge \frac{\alpha_0}{3}
      -2\arcsin(2\delta_e)
  \ge \frac{\alpha_0}{6}.
\]

\emph{Base angle bounds.} We now compare the directions $FM$ and $FN$ with the line $FG$. The triangle inequality gives
\[
  \operatorname{ang}(FM,FN)
  \le
  \operatorname{ang}(FM,FG)
  +
  \operatorname{ang}(FG,FN).
\]
Hence at least one of the two base angles at $F$ on the right hand side is at least $\alpha_0/12$. We can therefore choose $X\in\{M,N\}$ such that
\begin{equation}
  \label{eq:fan-proof-selected-direction}
  \operatorname{ang}(FX,FG)
  \ge \frac{\alpha_0}{12}.
\end{equation}
This choice controls the base angle at $F$. To estimate the base angle at $G$ with the same $X$, set
\[
  r:=\left(\frac12-\delta_e\right)H.
\]
The distance of $X$ to $\operatorname{aff}(e)$ is $H_{\mathrm{mid}}\ge H/2$, and the distances of $F$ and $G$ to this line are at most $\delta_eH$. Therefore $|XF|,|XG|\ge r$. Moreover,
\[
  \sin\operatorname{ang}(FX,GX)
  =
  \frac{
    \operatorname{dist}
      \bigl(F,\operatorname{aff}\{X,G\}\bigr)}
    {|XF|}
  \le\frac{\ell}{r}.
\]
By the short edge condition \eqref{eq:fan-edge-short},
\[
  \operatorname{ang}(FX,GX)
  \le\arcsin\!\left(\frac{\ell}{r}\right)
  \le\frac{\alpha_0}{24}.
\]
Together with \eqref{eq:fan-proof-selected-direction}, the triangle inequality therefore gives
\[
  \operatorname{ang}(GX,FG)
  \ge
  \operatorname{ang}(FX,FG)
  -\operatorname{ang}(FX,GX)
  \ge\frac{\alpha_0}{24}.
\]
Therefore,
\[
  \angle XFG\ge\frac{\alpha_0}{12},
  \qquad
  \angle XGF\ge\frac{\alpha_0}{24}.
\]
Choosing $\boldsymbol p_{e,j}:=X$ proves \eqref{eq:fan-base-angle}.

\emph{Distance bounds.} By definition, we have
\[
  d_{e,j}
  =\operatorname{dist}
    \bigl(X,\operatorname{aff}\{F,G\}\bigr).
\]
Using \eqref{eq:fan-proof-selected-direction}, we obtain
\[
  d_{e,j}
  =|XF|\sin\operatorname{ang}(FX,FG)
  \ge
  \left(\frac12-\delta_e\right)H
  \sin\!\left(\frac{\alpha_0}{12}\right).
\]
Moreover, $X,F_0\in K^{\mathrm{out}}$ and $\operatorname{diam}(K^{\mathrm{out}})\le 2\operatorname{diam}(K)$, so
\begin{equation*}
  d_{e,j}
  \le |XF|
  \le |XF_0|+|F_0F|
  \le \operatorname{diam}(K^{\mathrm{out}})+\delta_eH
  \le (C_{\mathrm{sr}}+\delta_e)H.
\end{equation*}
Here $C_{\mathrm{sr}}$ depends only on the shape regularity bound. For example, $C_{\mathrm{sr}}=2\sin^{-2}\alpha_0$ is sufficient. Hence \eqref{eq:fan-distance-bound} holds with
\[
  c_{\mathrm f}
  =\left(\frac12-\delta_e\right)
    \sin\!\left(\frac{\alpha_0}{12}\right),
  \qquad
  C_{\mathrm f}=C_{\mathrm{sr}}+\delta_e.
\]
For outer midpoints at a clipped aggregate, the same argument uses the full
triangle $\widehat K_A^{\mathrm{out}}$ in place of $K^{\mathrm{out}}$. For the
coarse-midpoint choice, it uses $K$ and $\rho=0$.
\end{proof}

\subsection{A Poincar\'e--Friedrichs inequality in an edge strip}
\label{subsec:pc-edge-strip}

\def\SExt{\widehat{\mathcal S}_e(\rho)}

The transfer estimate requires control of a continued polynomial difference inside an aggregate, using its trace on the corresponding virtual edge and its gradient in the aggregate interior. Here we prove the required strip inequality.  The argument uses one dimensional estimates along lines normal to the reference edge.

Let $e=[\boldsymbol a_e,\boldsymbol b_e]$ be an edge of a coarse triangle $K$, and set
\[
  \ell_e:=|e|,\qquad
  \boldsymbol t_e:=\frac{\boldsymbol b_e-\boldsymbol a_e}{\ell_e}.
\]
Let $\boldsymbol n_e$ be the unit outer normal of $e$. In the coordinates
\begin{equation}
  \label{eq:pc-strip-coord}
  \boldsymbol x=\boldsymbol a_e+s\boldsymbol t_e+t\boldsymbol n_e,
\end{equation}
define, for $\rho>0$, the rectangular strip
\begin{equation}
  \label{eq:pc-strip-domains}
    \mathcal R_e(\rho)
    :=\{\boldsymbol a_e+s\boldsymbol t_e+t\boldsymbol n_e:
               0<s<\ell_e,\ |t|<\rho\},
\end{equation}
and recall that
\begin{equation*}
  \SExt
  :=\{\boldsymbol a_e+s\boldsymbol t_e+t\boldsymbol n_e:
  -\rho<s<\ell_e+\rho,\ |t|<\rho\}.
\end{equation*}
Thus $\mathcal R_e(\rho)$ is a rectangle of side lengths $\ell_e$ and $2\rho$, while $\SExt$ is obtained by extending $\mathcal R_e(\rho)$ by $\rho$ beyond each endpoint of $e$ in the tangential direction. The two end rectangles in $\SExt\setminus\mathcal R_e(\rho)$ are used to contain the points on $\widetilde e$ whose orthogonal projections onto $\operatorname{aff}(e)$ fall outside of the segment $e$.

\begin{figure}[!ht]
\centering
    \includegraphics[width=0.5\linewidth]{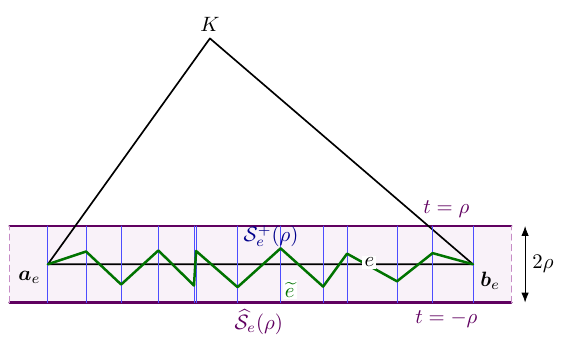}
\caption{The virtual edge (green), the two strip boundaries (purple), and normal lines (blue). The purple shaded region is the extended strip $\SExt$.}
\label{fig:pc-edge-strip}
\end{figure}

We have the following one dimensional estimate.
\begin{lemmaa}\label{lem:pc-anchored-1d}
Let $I$ be an interval of length $L>0$. For every $f\in H^1(I)$ and $t_0\in\overline I$,
\begin{equation}
    \|f\|_{L^2(I)}^2
    \le 2L|f(t_0)|^2+2L^2\|f'\|_{L^2(I)}^2.
    \notag
\end{equation}
Here $f(t_0)$ denotes the value at $t_0$ of the continuous representative of $f$ on $\overline I$.
\end{lemmaa}

\begin{proof}
The fundamental theorem of calculus and Cauchy--Schwarz give
\[
  |f(t)|^2
  \le 2|f(t_0)|^2
     +2|t-t_0|\int_{[t,t_0]}|f'(\xi)|^2\,\mathrm d\xi
  \le 2|f(t_0)|^2+2L\|f'\|_{L^2(I)}^2,
\]
where $[t,t_0]$ denotes the interval between the two points.  Integrating with respect to $t$ proves the assertion.
\end{proof}

\begin{lemmaa}\label{lem:pc-edge-strip-friedrichs}
Let $\SExt$ be the extended strip defined in \eqref{eq:pc-extended-strip},  and assume $\rho/\ell_e\le 1$. Let $\widetilde e$ be a finite polygonal chain formed by distinct fine grid edges, joining $\boldsymbol a_e$ to $\boldsymbol b_e$, such that
\begin{equation}
    \operatorname{dist}(\boldsymbol x, e) <\rho,
    \qquad\text{for every }\boldsymbol x\in\widetilde e.
    \notag
\end{equation}
Then, for every $r\in H^1(\SExt)$,
\begin{align}
    \|r\|_{L^2(\SExt)}^2
    \le C\big(&\rho\|r\|_{L^2(\widetilde e)}^2
                +\rho^2\|\nabla r\|_{L^2(\SExt)}^2\big).
                \label{eq:pc-strip-friedrichs}
\end{align}
\end{lemmaa}

\begin{proof}
We first take $r$ smooth and use the coordinates $(s,t)$ introduced in \eqref{eq:pc-strip-coord}.

For each $s\in(0,\ell_e)$, let
\[
  L_s:=\{(s,t):t\in\mathbb R\}
\]
be the line perpendicular to $e$ through $(s,0)$. The tangential coordinate varies continuously along the virtual chain from $0$ to $\ell_e$.  Hence $L_s$ intersects $\widetilde e$ for every $s\in(0,\ell_e)$. Choose the intersection point with the smallest normal coordinate, and write it as $(s,g(s))$. Equivalently, set
\[
  g(s):=\min\{t:(s,t)\in\widetilde e\}.
\]
Then $g$ is measurable and satisfies $|g(s)|<\rho$.
Let \(\boldsymbol\tau_\sigma\) denote the unit tangent vector to a segment \(\sigma\subset\widetilde e\). Then the projected coordinate along \(e\) satisfies
\[
\mathrm ds
  =
  (\boldsymbol\tau_\sigma\cdot\boldsymbol t_e)\,\mathrm d\ell,
\]
where \(\ell\) is the arclength coordinate along \(\sigma\).
Integrating over the projections of the nonvertical segments of $\widetilde e$ gives
\begin{align}
  \int_0^{\ell_e}|r(s,g(s))|^2\,\mathrm ds
  &\le \sum_{\sigma\subset\widetilde e}
       \int_\sigma |r|^2
          |\boldsymbol\tau_\sigma\cdot\boldsymbol t_e|\,\mathrm d\ell
       \notag\\
  &\le \|r\|_{L^2(\widetilde e)}^2.
  \label{eq:pc-selected-trace}
\end{align}

Now we estimate on the central rectangle $\mathcal R_e(\rho)$. For almost every $s\in(0,\ell_e)$, apply Lemma~\ref{lem:pc-anchored-1d} on $(-\rho,\rho)$ with anchor $t_0=g(s)$:
\[
  \int_{-\rho}^{\rho}|r(s,t)|^2\,\mathrm dt
  \le 4\rho|r(s,g(s))|^2
     +8\rho^2\int_{-\rho}^{\rho}|\partial_t r(s,t)|^2\,\mathrm dt.
\]
After integration in $s$ and use of \eqref{eq:pc-selected-trace},
\begin{equation}
  \|r\|_{L^2(\mathcal R_e(\rho))}^2
  \le 4\rho  \|r\|_{L^2(\widetilde e)}^2 
       +8\rho^2 \|\partial_t r\|_{L^2(\mathcal R_e(\rho))}^2.
\label{eq:pc-central-strip}
\end{equation}

It remains to estimate the $L^2$-norm of $r$ on the two end rectangles in $\SExt\setminus\mathcal R_e(\rho)$. To this end, we compare its values there with those at points shifted tangentially by a distance $\rho$ into the central rectangle $\mathcal R_e(\rho)$. Fix the normal coordinate $t\in(-\rho,\rho)$.  For tangential coordinate $s\in(-\rho,0)$, the shifted point $(s+\rho,t)$ belongs to $\mathcal R_e(\rho)$, and
\[
  r(s,t)
  =
  r(s+\rho,t)
  -
  \int_s^{s+\rho}\partial_s r(\zeta,t)\,\mathrm d\zeta.
\]
By Cauchy--Schwarz,
\[
  \begin{aligned}
    |r(s,t)|^2
    &
    \le
    2|r(s+\rho,t)|^2
    +
    2\rho\int_{-\rho}^{\rho}
      |\partial_s r(\zeta,t)|^2\,\mathrm d\zeta.
  \end{aligned}
\]
Integrating over $s\in(-\rho,0)$ gives
\begin{equation}
  \label{eq:stripPF_left}
  \int_{-\rho}^{0}|r(s,t)|^2\,\mathrm ds
  \le
  2\int_0^\rho |r(s,t)|^2\,\mathrm ds
  +
  2\rho^2\int_{-\rho}^{\rho}
    |\partial_s r(\zeta,t)|^2\,\mathrm d\zeta.
\end{equation}
Similarly, for the right end rectangle, comparison with the shifted point $(s-\rho,t)$ yields
\begin{equation}
  \label{eq:stripPF_right}
  \int_{\ell_e}^{\ell_e+\rho}|r(s,t)|^2\,\mathrm ds
  \le
  2\int_{\ell_e-\rho}^{\ell_e}|r(s,t)|^2\,\mathrm ds
  +
  2\rho^2\int_{\ell_e-\rho}^{\ell_e+\rho}
    |\partial_s r(\zeta,t)|^2\,\mathrm d\zeta.
\end{equation}

Adding the two estimates \eqref{eq:stripPF_left}--\eqref{eq:stripPF_right} and the integral over the central interval, then integrating over $t\in(-\rho,\rho)$, gives
\begin{equation}
  \|r\|_{L^2(\SExt)}^2
  \le
  3\|r\|_{L^2(\mathcal R_e(\rho))}^2
  +
  2\rho^2
  \|\partial_s r\|_{L^2(\SExt)}^2.
  \label{eq:pc-strip-end-caps}
\end{equation}

Combining \eqref{eq:pc-central-strip} and \eqref{eq:pc-strip-end-caps}  proves \eqref{eq:pc-strip-friedrichs}. For each admissible chain $\widetilde e$, the estimate extends to all $r\in H^1(\SExt)$ by density and continuity of the trace on its finitely many constituent segments, with the same constant.
\end{proof}

\renewcommand{\bibsection}{\section*{\refname}}

\bibliographystyle{elsarticle-num}
\bibliography{refs}

\end{document}